\documentclass[12pt,reqno,oneside]{amsart}
\usepackage{amssymb}
\usepackage{amsmath}
\usepackage{mathtools}
\usepackage{amsthm}
\usepackage{mathrsfs}
\usepackage{geometry}
\usepackage[T1]{fontenc}
\usepackage{cite}

\usepackage{mathdots} 
\usepackage{nicematrix}

\usepackage{fullpage}

\usepackage{commath}

\usepackage{hyperref}
\hypersetup{hidelinks}
\usepackage{multirow}

\usepackage{xcolor}
\usepackage{breqn}
\usepackage{tikz}
\usetikzlibrary{matrix}

\input colordvi

\newtheorem{thm}[equation]{Theorem}

\newtheorem{lem}[equation]{Lemma}

\newtheorem{prop}[equation]{Proposition}
\newtheorem{definition}[equation]{Definition}

\numberwithin{equation}{section}

\renewcommand\a{\alpha}

\renewcommand\d{\delta}

\newcommand{\Z}{{\mathbb{Z}}}
\newcommand{\R}{{\mathbb{R}}}

\newcommand{\C}{{\mathbb{C}}}
\newcommand{\A}{{\mathbb{A}}}
\newcommand{\Q}{{\mathbb{Q}}}

\renewcommand\Re{\operatorname{Re}}

\newcommand{\ttwo}[4]{
$\begin{smallmatrix}{ 1} & { 2}
\\ { 3} & { 4} \end{smallmatrix}$}
\newcommand{\tthree}[9]{
$\begin{smallmatrix}{ 1} & { 2} & { 3}
\\ { 4} & { 5} & { 6} \\ { 7} & { 8} & { 9} \end{smallmatrix}$}

\newcommand{\sgn}{\operatorname{sgn}}

\newcommand{\bone}{\boldsymbol{1}}

\newcommand{\GL}{\operatorname{GL}}

\newcommand{\Inv}{\operatorname{Inv}}
\newcommand{\Exp}{\operatorname{Exp}}
\newcommand{\Var}{\operatorname{Var}}
\newcommand{\overU}{\overline{U}}

\title{Integral representations for Bessel functions on $\operatorname{GL}(n,\mathbb{R})$}
\author{Doyon Kim}
\address{Institute of Mathematics, EPFL, 1015 Lausanne, Switzerland}
\email{doyon.kim@epfl.ch}
\date{December 2, 2026}
\begin{document}
\subjclass[2020]{11F72, 11F70, 33C70, 42B20.}

\keywords{Bessel functions, Whittaker functionals,
Kuznetsov trace formula, oscillatory integrals,
Mellin--Barnes integrals, birational maps.}
\begin{abstract}
Bessel functions on $\operatorname{GL}(n,\mathbb{R})$ are defined as the kernels of integral transforms in Kuznetsov trace formulas, although such kernel representations remain to be justified in general. We give a rigorous interpretation of the oscillatory integrals proposed by Buttcane as representations of the Bessel functions by establishing their convergence, and show that the Bessel kernels are necessarily given by these integrals. We further derive explicit Mellin--Barnes representations in arbitrary rank and prove their convergence as iterated improper integrals. The key ingredient is a birational change of variables developed in the author's earlier works on Whittaker functionals, which reduces the Bessel integrals into oscillatory integrals with Laurent polynomial phase.
\end{abstract}

\maketitle

\tableofcontents

\section{Introduction}
Bessel functions appear frequently in the theory of automorphic forms. The Fourier expansions of Maass cusp forms on $\GL(2)$ involve $K$-Bessel functions, and their Mellin transforms give the archimedean Gamma factors of the associated $L$-functions. Bessel functions also appear in the trace formulas of Petersson \cite{petersson1932entwicklungskoeffizienten} and Kuznetsov \cite{kuznetsov1981petersson}, as well as in the Voronoi summation formula \cite{voronoi1904voronoi}. These formulas are widely used in analytic studies of automorphic forms, with applications including subconvexity bounds for $L$-functions, shifted convolution sums, and equidistribution problems.
\par
The generalization of these formulas to groups of higher rank naturally leads to a higher-rank generalization of classical Bessel functions. Voronoi summation formulas for $\GL(n)$, $n>2$ are developed in \cite{goldfeld2008voronoi}, \cite{ichino2013voronoi},  \cite{miller2006automorphic}, and \cite{miller2011voronoi}. The integral kernels appearing in the associated Hankel transforms, which Qi calls \emph{fundamental Bessel functions}, are studied in \cite{qi2020fundamental}. The Kuznetsov trace formulas for higher-rank groups are developed in \cite[Section 11.6]{goldfeld2006automorphic} (worked out by Xiaoqing Li), \cite{blomer2013applications}, \cite{buttcane2016spectral}, and \cite{goldfeld2013kuznetsov}. These formulas play a central role in studying automorphic forms of higher rank and their $L$-functions, with applications to subconvexity bounds and moments of $L$-functions, large sieve inequalities, spectral reciprocity, and more. See, for example, \cite{li2011gl3gl2bounds,li2012gl3maassnorm,young2011gl3gl2second,munshi2015twistgl3subconv,blomer2020gl3subconv,blomer2017gl3kuznetsovlevel,blomer2019gl3largesieve,blomer2019gl4gl2reciprocity,blomer2025symsqmoments}. \par 
Bessel functions are closely related to the representation-theoretic notion of Bessel distributions, and consequently to Whittaker functionals. A Bessel distribution associated to an irreducible admissible generic representation $(\pi,V)$ of $G$ is defined by the pairing $f\mapsto\langle\lambda,\pi^*(f)\lambda'\rangle$ for $f\in C_c^\infty(G)$, where $\lambda$ is a Whittaker functional for $\pi$ and $\lambda'$ is a Whittaker functional for its contragredient representation $\pi^*$ (see \cite[(2.1)]{baruch2001bessel}). The construction of such distributions goes back to the work of Gelfand--Kazhdan \cite{gelfand1975representation} and Shalika \cite{shalika1974multiplicity} on the uniqueness of Whittaker models, and their analytic properties are studied in \cite{baruch2001bessel}. On the other hand, the integral transforms on the geometric side of the Kuznetsov trace formula can be expressed in terms of integrals of Whittaker functions against Whittaker characters, drawing a clear analogy with the construction of Bessel distributions. Indeed, in the nonarchimedean setting, the functions representing Bessel distributions have been shown to have an explicit description in terms of such integrals (see \cite{baruch2005bessel},\cite{chai2017weak}, and \cite{miao2024bessel}).
\par
In \cite{KimWhittakerII} and \cite{kim2024pt1} by the author, Whittaker functionals for principal series representations of $\GL(n,\R)$ are realized as equivariant distributions on $\GL(n,\R)$, whose restrictions to the open Schubert cell are given by smooth functions. It is shown that these Whittaker distributions admit canonical extensions from the open Schubert cell to $\GL(n,\R)$, giving a new proof of the existence of Whittaker functionals. The main ingredient is a birational map $R_w$ associated to each Weyl element $w$, which simplifies the description of the singularities of Whittaker distributions. From a more classical point of view, this map provides a birational change of variables in Jacquet integrals, facilitating their analytic continuation via integration by parts. In view of the connection between Bessel functions and Whittaker functionals described above, it is natural to study Bessel functions via the same birational map.
\par
In \cite{buttcane2024bessel}, Buttcane outlined a systematic theory of Bessel functions on the group $\GL(n,\R)$, formulated as a series of conjectures concerning the construction and properties of the integral kernels in the Kuznetsov trace formula. Starting from a $\GL(n)$ Kuznetsov trace formula, the \emph{Interchange of Integrals Conjecture} (IoIC) asserts that the integral transforms in the formula can be expressed in terms of kernels, which he calls Bessel functions and denotes by $K_w$, with $w$ a relevant Weyl element. Further conjectures are then formulated to describe the properties of these functions, including their differential equations, power series expansions, and asymptotics. In particular, the \emph{Direct Integral Representation Conjecture} (DIRC) proposes a simple representation of the Bessel functions as oscillatory integrals of several variables, which we denote by $\mathcal I_w$. Moreover, the \emph{Mellin--Barnes Integrals Conjecture} (MBIC) states that the Bessel functions can be written as Mellin--Barnes-type integrals along vertical contours, bent slightly for convergence. In \cite{buttcane2025bessel}, many of these conjectures, including IoIC, DIRC, and MBIC, are verified for the group $\GL(4,\R)$. \par
The integral construction of the Bessel kernels $K_w$ is analogous to the integral description of Bessel distributions in the nonarchimedean setting discussed above (see also the discussion on Bessel distributions in Section~5.2 of \cite{buttcane2024bessel}). Buttcane's work develops the corresponding theory at the archimedean place, where the convergence of the integral representations poses a central difficulty. In particular, for nontrivial $w$, the direct oscillatory integral $\mathcal I_w$ proposed by Buttcane fails to converge absolutely for any choice of spectral parameters, and its convergence should be justified. Similarly, to obtain the Mellin--Barnes representations, the convergence of the multidimensional contour integrals must be established. In \cite[Section~5]{buttcane2025bessel} Buttcane states that the direct oscillatory integrals are conditionally convergent and outlines an approach to justifying their convergence, but does not provide a proof. For the Mellin--Barnes representations, he allows the vertical contours to be bent for convergence, and obtains explicit representations for $\GL(4)$. \par 
In this paper, we provide analytic foundations for such integral representations in arbitrary rank and establish the predicted identities under suitable conditions. Our main results are summarized as follows.
\begin{thm}
For $\GL(n,\R)$, $n\geq 2$, and every relevant Weyl element $w\neq 1$, the following hold.
\begin{enumerate}
\item[(i)] The direct oscillatory integral $\mathcal I_w$ proposed in DIRC converges in the sense of rectangular truncation (of Pringsheim type) in a suitable region of spectral parameters and admits a holomorphic continuation to a neighborhood of the tempered parameters.
\item[(ii)] For tempered spectral parameters, whenever the Bessel kernel $K_w$ admits the Whittaker integral representation \eqref{eq:Kwtildedef}--\eqref{eq:Kwdef2}, it agrees with the holomorphically continued value of $\mathcal I_w$, thereby establishing DIRC.
\item[(iii)] The direct integral $\mathcal I_w$ admits an explicit Mellin--Barnes representation for tempered parameters, converging as an iterated improper integral along straight vertical contours. The integrations can be performed in any order, with independent convergence at both ends at every stage.
\end{enumerate}
\end{thm}
For the precise statements, see Theorems~\ref{thm:Iwconvergence}, \ref{thm:DIRC}, and \ref{thm:ordinary}. The notion of convergence in (i) is given in Definition~\ref{def:rectangular-conv}. In particular, the third assertion establishes the representations predicted by MBIC whenever $K_w$ admits the Whittaker integral representation.
\par 
The oscillatory integrals $\mathcal I_w$ in DIRC can be viewed as pairings of Whittaker distributions with another Whittaker character, so the birational map $R_w$ introduced above plays a key role in their analysis. A surprising feature of this map is that it simultaneously simplifies the unipotent character, the diagonal component of the UDL decomposition, and the Jacobian of the change of variables. Unlike Jacquet integrals, however, the direct integrals involve two Whittaker characters. Under the birational change of variables, the phase of one character is simplified to a sum of reciprocals of the integration variables, at the expense of turning the phase of the other into a more complicated Laurent polynomial. \par 
The resulting Laurent polynomials, however, have yet another surprising property. When we represent them by a matrix $E$ whose entries record the exponents of the variables, we can find a positive vector $\tau$ such that $E\tau$ is also positive (see Lemma~\ref{lem:positive-weights}). This allows us to establish the convergence of the direct integrals using Newton polytope analysis together with multidimensional van der Corput estimates. Moreover, this positivity property provides suitable vertical contours for the Mellin--Barnes representation. Thus the same combinatorial structure of $R_w$ is used to establish convergence of both the direct oscillatory integrals and their Mellin--Barnes representations.
\par
In Section~\ref{sec:Bessel}, we give a brief summary of Buttcane's program and an outline of the proofs in this paper. In Section~\ref{sec:Birational}, we recall the explicit formula for the birational map $R_w$ and establish its combinatorial properties. We then develop preliminary results on multivariable oscillatory integrals using van der Corput methods in Section~\ref{sec:oscillatory}, and prove the convergence and analytic continuation of the direct integrals in Section~\ref{sec:conv}. Finally, we prove the Direct Integral Representation Conjecture under suitable conditions in Section~\ref{sec:DIRC} and give an explicit Mellin--Barnes representation of the direct integrals in Section~\ref{sec:MBIC}. 

\section*{Acknowledgements}
I would like to thank Jack Buttcane for valuable discussions throughout the development of this work. I thank F\'elicien Comtat for introducing me to Buttcane's work and pointing out its relevance to my research, and Valentin Blomer for helpful discussions and suggestions. I also thank Stephen D. Miller for suggesting the study of Whittaker distributions, from which the present work grew, and for his comments on the manuscript. \par

This work was partially supported by ERC Advanced Grant 101054336 and Germany’s 
Excellence Strategy grant EXC-2047/1 - 390685813. Part of this work was carried out at EPFL.
\section{Bessel functions on $\GL(n,\R)$} \label{sec:Bessel}
In this section, we give an outline of the construction of Bessel functions proposed by Buttcane in \cite{buttcane2024bessel,buttcane2025bessel} and state our main results.
\subsection{Notation}
We write $e(z)=e^{2\pi i z}$. For $v=(v_1,\ldots,v_n)\in \C^n$, we denote its Euclidean norm by $\| v\|$, and write $\Re v=(\Re v_1,\ldots, \Re v_n)$. For two real vectors $x,y\in \R^n$, we write $x\geq y$ if $x_i\geq y_i$ for all $1\leq i\leq n$. For $a\in\R^\times,\ \ell\in\Z,\ s\in\C$, define
\begin{equation}\label{def:chi}
 \chi_s^\ell(a)=\operatorname{sgn}(a)^\ell |a|^s.
\end{equation}
Let $G=\GL(n,\R)/\R^+$, and let $U$ be the upper-triangular unipotent subgroup of $G$. We let $\psi_I$ denote the standard Whittaker character defined by
\begin{equation}\label{psiI-def}
\psi_I(u)=e(u_{1,2}+u_{2,3}+\cdots+u_{n-1,n}).
\end{equation}
Let $Y\subset G$ be the diagonal subgroup and $Y^+\subset Y$ its subgroup where every entry is positive. For $y\in Y$, we let
\begin{equation}\label{psiy-def}
 \psi_y(u)=\psi_I(yuy^{-1}).
\end{equation}
For $\mu=(\mu_1,\ldots,\mu_n)\in\C^n$ with $\sum_i\mu_i=0$ and $\delta\in(\Z/2\Z)^n$, we define the power function $I_{\mu,\delta}$ by
\begin{equation}\label{power-function}
 I_{\mu,\delta}(\operatorname{diag}(a_1,\ldots,a_n))
 =\prod_{i=1}^n\chi_{\rho_i+\mu_i}^{\delta_i}(a_i),
 \quad
 \rho_i=\frac{n+1-2i}{2}.
\end{equation} 
Accordingly, we write \begin{equation}\label{eq:halfsum}\rho=(\frac{n-1}{2},\frac{n-3}{2},\ldots,\frac{1-n}{2}).\end{equation} We say a principal series parameter $\mu\in \C^n$ is tempered if $\Re \mu_i=0$ for all $i$. \par 
Let $W$ be the Weyl group. For $w\in W$, we define
\begin{equation}\label{Uw-def}
U_w=U\cap w^{-1}Uw, \quad  \overline U_w=U\cap w^{-1}U^T w.
\end{equation}
We say that $w\in W$ is a relevant Weyl element if $w$ is an antidiagonal block matrix whose blocks are identity matrices. We denote a relevant Weyl element by $w=w(a_1,\ldots,a_k)$ with $a_1+\cdots+a_k=n$, if its nonzero blocks are
$I_{a_1},\ldots,I_{a_k}$ from upper right to lower left. We write $W^{\mathrm{rel}}$ for the set of relevant Weyl elements, and $w_l=w(1,\ldots,1)$ for the long Weyl element.

For $w\in W^{\mathrm{rel}}$, let $Y_w\subset Y$ be the set satisfying the
compatibility condition
\begin{equation}\label{compatibility}
\psi_y(wuw^{-1})=\psi_I(u),\quad u\in U_w(\R).
\end{equation}
Set
\[
 G_w=U(\R)Y_w\bigl(w\overline U_w(\R)w^{-1}\bigr),
 \quad G_{w_l}=U(\R)YU(\R)^T.
\]
On the open set $G_{w_l}$ define
\begin{equation}\label{whittakerpower}
I_{\mu,\delta}^W(xyu^T)=\psi_I(x)I_{\mu,\delta}(y).
\end{equation}
We call $I_{\mu,\delta}^W$ a Whittaker-like power function.
\subsection{Buttcane's program}
The Kuznetsov formula relates sums of products of Fourier--Whittaker coefficients against a test function $f$ (the spectral side) to sums of Kloosterman sums weighted by integral transforms of $f$ (the geometric side). The Kloosterman sums are indexed by the Weyl elements, and only the relevant Weyl elements appear on the geometric side. For each relevant Weyl element $w$, the associated integral transform $H_w(f,y)$ takes a diagonal matrix $y\in Y$ as its argument, where $y$ is determined by the Fourier indices and the moduli of the Kloosterman sum. Whenever the
corresponding Kloosterman sum is nonzero, $y$ satisfies the compatibility condition \eqref{compatibility}, so that $y\in Y_w$. \par 
In \cite{buttcane2024bessel}, Buttcane aims to express these integral transforms in terms of kernel functions depending on $w$, $y$, and the spectral parameters, and to obtain explicit representations of these functions and study their properties. We focus on the part of his program that concerns integral representations.
\par
Write $K=O(n)$, $M=K\cap Y$, and $\chi_\delta(m)=\prod_i m_{ii}^{\delta_i}$ for $m\in M$. Let $\sigma$ be a unitary, irreducible, and finite dimensional representation of $K$. Following \cite[(16)]{buttcane2024bessel}, we define the matrix-valued Jacquet--Whittaker function
\begin{equation}\label{eq:Wsigma}
W_\sigma(g,\mu,\delta)
=\int_{U} I_{\mu,\delta,\sigma}(w_l xg)
\overline{\psi_I(x)}\,dx,
\end{equation}
with
\[
I_{\mu,\delta,\sigma}(uak)
=I_{\mu,\delta}(a)\Sigma_{\delta,\sigma}\sigma(k),
\quad
\Sigma_{\delta,\sigma}
=\frac{1}{|M|}\sum_{m\in M}\chi_\delta(m)\sigma(m),
\]
for $u\in U$, $a\in Y^+$, and $k\in K$. The integral \eqref{eq:Wsigma} converges absolutely when $\Re (\mu_i-\mu_j)>0$ for $i<j$, and elsewhere $W_\sigma$ denotes its holomorphic continuation. In our treatment of the Direct Integral Representation
Conjecture, we use the usual scalar-valued Whittaker
functions, and we explain their relation to $W_\sigma$
there.

Let $\Lambda$ denote the weight of a family of automorphic representations, and let $i\mathfrak a_0^*(\Lambda)$ denote its tempered spectral parameters, with Plancherel measure $d\operatorname{spec}\mu$. In particular, $i\mathfrak a_0^*(0)$ consists of the purely imaginary parameters with $\sum_i\mu_i=0$. The study of the integral transform $H_w(f,y)$ reduces
to that of integrals of the form
\begin{equation}\label{eq:Kuznetsov-transform}
\int_{\overline U_w}\int_{i\mathfrak a_0^*(\Lambda)}
f(\mu)W_\sigma(ywut,\mu,\delta)\,d\operatorname{spec}\mu\,
 \overline{\psi_I(u)}\,du,
\end{equation}
where $f$ is a suitable spectral test function,
$y\in Y_w$, and $t\in G$
(see \cite[Section~3, (7)]{buttcane2024bessel}). The \emph{Interchange of Integrals Conjecture} (IoIC) asserts that this transform admits a kernel $\widetilde K_w(y,t,\Lambda,\mu,\delta,\sigma)$, smooth in $y$ and $t$, and polynomially bounded in $\mu$. Formally interchanging the two integrals in \eqref{eq:Kuznetsov-transform} suggests that the kernel is given by
\begin{equation}\label{eq:Kwtildedef}
\widetilde K_w(y,t,\Lambda,\mu,\delta,\sigma)
=\int_{\overline U_w}
W_\sigma(ywut,\mu,\delta)\overline{\psi_I(u)}\,du.
\end{equation}
The integral on the right is not in general absolutely
convergent. In \cite[Section~1.4]{buttcane2025bessel},
Buttcane proposes to introduce a smooth dyadic partition
of unity in suitably chosen coordinates and conjectures
that the resulting series converges absolutely (the weak
IoIC), or even rapidly (the strong IoIC).
\par
Assuming IoIC, Buttcane shows, using the uniqueness of Whittaker functionals, that (see \cite[Proposition~1]{buttcane2024bessel})
\begin{equation}\label{eq:Kwdef}
\widetilde K_w(y,t,\Lambda,\mu,\delta,\sigma)
=K_w(y,\Lambda,\mu,\delta)W_\sigma(t,\mu,\delta),
\end{equation}
where $K_w$ is scalar-valued and independent of $\sigma$. These functions are called the Bessel functions. The \emph{Analytic Continuation Conjecture} further asserts that the Bessel functions are entire in the spectral parameter and that those at higher weight are obtained by continuation from the principal series, so that
\[
K_w(y,\Lambda,\mu,\delta)=K_w(y,0,\mu,\delta).
\]
In the present paper, we restrict ourselves to tempered principal-series parameters, and write
\begin{equation}\label{eq:Kwdef2}
K_w(y,\mu,\delta)=K_w(y,0,\mu,\delta).
\end{equation}
Thus the Analytic Continuation Conjecture is not used in our setting.
\par
Buttcane's subsequent conjectures seek to characterize $K_w$ by differential equations and to express it in terms of Frobenius series solutions. The Asymptotics Theorem in \cite{buttcane2024bessel} determines the coefficients of these solutions under the relevant conjectures. In this paper, we instead take as our starting point the direct integral representation proposed in \cite[Section~5.5.1]{buttcane2024bessel}. For $w\in W^{\mathrm{rel}}$ and $y\in Y_w$, consider the formal integral
\begin{equation}\label{direct-integral-formal}
 \mathcal I_w(y,\mu,\delta)
 =\int_{\overline U_w(\R)}
 I_{\mu,\delta}^W(ywu)\,\overline{\psi_I(u)}\,du.
\end{equation}
The \emph{Direct Integral Representation Conjecture} (DIRC) in \cite[Section~1.4]{buttcane2025bessel} asserts that
\[
K_w(y,\mu,\delta)=\mathcal I_w(y,\mu,\delta).
\]
Unlike \eqref{eq:Kwtildedef}, this integral involves only the Whittaker-like power function, rather than a Jacquet--Whittaker function. In \cite[Section~5]{buttcane2025bessel}, Buttcane
refers to it as a conditionally convergent integral and
outlines a possible approach to justifying its convergence,
but leaves the details of the convergence argument open.
\par
Finally, the \emph{Mellin--Barnes Integrals Conjecture} (MBIC) states that the Bessel functions admit representations as finite sums of multidimensional inverse Mellin integrals of quotients of Gamma functions, allowing the vertical contours to be bent for convergence.
In \cite{buttcane2025bessel}, Buttcane establishes the MBIC for $\GL(4,\R)$ by deriving candidate Mellin--Barnes
representations from $\mathcal I_w$ and identifying them
with $K_w$ using differential equations and asymptotics. The Interchange of Integrals Conjecture is also established
in this rank, although the strong version remains unresolved
for $w_{2,2}$. 
\subsection{Formulas for Mellin transforms}
Let us record the Mellin transform formulas used in the subsequent sections. For a suitable function $f$, its signed Mellin transform and the corresponding inversion formula are given by
\begin{equation}\label{signed-Mellin}
 \widehat f(z,\ell)=\int_{\R^\times}f(x)\chi_{z-1}^\ell(x)\,dx,
 \quad
 f(x)=\frac{1}{2}\sum_{\ell=0}^1\int_{\operatorname{Re}z=c}
 \widehat f(z,\ell)\chi_{-z}^\ell(x)\frac{dz}{2\pi i}.
\end{equation}
For $0<\Re s<1$, we have
\begin{equation}\label{exMellin}
\begin{aligned}
\int_{0}^{\infty} e(x) x^{s-1}dx &=(2\pi)^{-s}\Gamma(s) i^{s},\\
\int_{0}^{\infty} e(-x) x^{s-1}dx &=(2\pi)^{-s}\Gamma(s) i^{-s}. 
\end{aligned}
\end{equation}
For $0<\Re z<1$, we let $G_{\ell}(z)$ denote the signed Mellin transform of $e(x)$ of parity $\ell$, given by
\begin{equation}\label{eq:Gell}
 \begin{aligned}
G_\ell(z)=\int_{\R^\times}e(x)\chi_{z-1}^\ell(x)\,dx =2i^\ell(2\pi)^{-z}\Gamma(z)
 \cos\Bigl(\frac\pi2(z-\ell)\Bigr)
 \end{aligned}
\end{equation}
by
\eqref{exMellin}. Formally using \eqref{signed-Mellin}, Mellin inversion of $e(x)$ gives
\begin{equation}\label{eq:exinversion}e(x)=\frac12\sum_{\ell=0}^1\int_{\operatorname{Re}z=c}
G_\ell(z)\chi_{-z}^\ell(x)\frac{dz}{2\pi i},\end{equation}
for $x\in \R^\times$ and $0<c<1$. More precisely, by \cite[(51)]{buttcane2025bessel}, we have
\[
e(x)=\lim_{\theta\to\pi/2^-}
\frac12\sum_{\ell=0}^1
\int_{\Re z=c}
\frac{\cos(\theta z-\pi\ell/2)}
{\cos(\pi(z-\ell)/2)}
G_\ell(z)\chi_{-z}^\ell(x)
\frac{dz}{2\pi i},
\]
where the integrals converge absolutely for $0<\theta<\pi/2$.

\subsection{Outline of the proofs}
Applying the birational change of variables $R_w$ to the direct integral $\mathcal I_w$, we obtain an integral $\mathcal I_w^{(R)}$ given by \eqref{IwR-after-R}. For $a>0$, let $\mathcal T_a$ denote the set of spectral parameters with $\sum_i\mu_i=0$ and $\|\Re\mu\|<a$, and let $\mathcal C_a$ denote its subset consisting of the parameters satisfying $\Re\mu_1<\cdots<\Re\mu_n$. We first prove the convergence and holomorphy of $\mathcal I_w^{(R)}$ on $\mathcal T_a$ for some $a>0$ (Proposition~\ref{prop:IwR-convergence}). We then establish the convergence of the original integral $\mathcal I_w$ on $\mathcal C_a$, where the Jacquet integrals are known to converge absolutely, and show that it agrees with $\mathcal I_w^{(R)}$ up to an explicit factor (Theorem~\ref{thm:Iwconvergence}). This gives the holomorphic continuation of $\mathcal I_w$ to $\mathcal T_a$.
\par
To establish DIRC, we construct a $K$-finite vector whose restriction to the unipotent subgroup is integrable and whose associated Whittaker function does not vanish at the identity (Lemma~\ref{lem:integrable-vector}). For this choice of vector, we justify the extraction of the scalar factor in \eqref{eq:Kwtildedef}--\eqref{eq:Kwdef2} and show that it is given by $\mathcal I_w$ in our convention for principal series representations (Theorem~\ref{thm:BesselkernelIw}). After reconciling the two conventions using Lemma~\ref{lem:mu-reversal}, we establish $K_w=\mathcal I_w$ whenever $K_w$ admits the Whittaker integral representation (Theorem~\ref{thm:DIRC}).
\par
For the Mellin--Barnes representation, we formally apply the Mellin expansion \eqref{eq:exinversion} to Laurent monomials in the phase of $\mathcal I_w^{(R)}$, and justify the resulting expression by establishing decay and H\"older continuity estimates (Lemma~\ref{lem:ferbound}). This allows us to carry out Mellin inversion along straight vertical contours as an iterated improper integral (Theorem~\ref{thm:ordinary}).
\section{Birational change of variables}\label{sec:Birational}
We recall the change of variables from \cite{KimWhittakerII}. The map is defined using path notation described below. Throughout this section, we use $r$, instead of $n$, for the rank to distinguish it from the unipotent matrix $n$ used in the birational coordinates. Let $w$ be a Weyl element of $\GL(r,\R)$, and let $\pi\in\mathfrak{S}_r$ be the permutation defined by
\begin{equation}\label{pidef}
 w_{i,j}=\d_{j=\pi(i)}.
\end{equation}
Recall that
\[
\overline{U}_w
=
U\cap w^{-1} U^T w.
\]
We shall assign a set of coordinates on $w\overline{U}_w$ that describes
the entries of $wn$, where $n\in\overline{U}_w$.

Let $e_{i,j}$ be an elementary matrix with $1$ in the $(i,j)$-entry
and zeros in all other entries. Then
\[
w e_{i,j}w^{-1}=e_{\pi^{-1}(i),\pi^{-1}(j)}.
\]
The entries $n_{i,j}$ of $n=(n_{i,j})\in\overline{U}_w$ above the
main diagonal are free if
\[
\pi^{-1}(i)>\pi^{-1}(j),
\]
and zero otherwise. Let
\begin{equation}\label{invpiinv}
 \Inv(\pi^{-1})
 =
 \{(i,j)\mid i<j,\ \pi^{-1}(i)>\pi^{-1}(j)\}
\end{equation}
denote the set of indices of free entries in $n\in\overline{U}_w$. If a matrix $X$ has entries $x_{i,j}$, then the entries of $wX$ are
\[
(wX)_{i,j}
=
\sum_{k=1}^r w_{i,k}x_{k,j}
=
x_{\pi(i),j}.
\]
Accordingly, we denote the entries of $wn$ as
\begin{equation}\label{wnentries}
(wn)_{i,j}=n_{\pi(i),j},
\quad\text{or equivalently,}\quad
n_{i,j}=(wn)_{\pi^{-1}(i),j}.
\end{equation}
By \eqref{invpiinv}, the entries $n_{i,j}$ of $wn$ are free if
$(i,j)\in\Inv(\pi^{-1})$. We call these entries the \emph{free variables of}
$wn$. By \eqref{pidef}, $n_{i,j}=1$ if $i=j$. Finally,
$n_{i,j}=0$ if $i>j$ or $\pi^{-1}(i)<\pi^{-1}(j)$. We denote the set of free
variables as $V_w$, so
\begin{equation}\label{coords}
 V_w
 =
 \{n_{i,j}\mid(i,j)\in\Inv(\pi^{-1})\}.
\end{equation}
We often use the notation $\a=(i,j)$ for
$(i,j)\in\Inv(\pi^{-1})$.

The following theorem collects the properties of the birational map
that we shall use.

\begin{thm}\label{biratlthm}
For each $w\in W$, there exists a birational map $R=R_w$
\[
V_w\simeq \R^{\abs{V_w}}
\stackrel{R}{\longrightarrow}
\{u_{i,j}\mid(i,j)\in\Inv(\pi^{-1})\}
\simeq \R^{\abs{V_w}}
\]
which satisfies the following properties:
\begin{enumerate}
\item[(i)]
$R$ is smooth, of maximal rank, on
$(\R^\times)^{\abs{V_w}}$.

\item[(ii)]
Let $wu$ denote the matrix obtained from $wn$ by replacing
$n_\a\in V_w$ with $u_\a$. If each $n_{i,j}\neq0$, then
$wu$ decomposes as
\[
wu=x b,
\]
where $x\in U$ and $b\in B_-$. The $i$-th superdiagonal entry
$x_{i,i+1}$ of $x$ is given by
\[
x_{i,i+1}
=
\sum_{n_\alpha\in B_w(i+1)}
\frac{1}{n_\alpha},
\]
where $B_w(i)\subseteq V_w$, $2\leq i\leq r$, is defined in
Definition~\ref{def:bwi}. Thus
\[
\sum_{i=1}^{r-1}x_{i,i+1}
=
\sum_{n_\alpha\in V_w}\frac{1}{n_\alpha}.
\]

\item[(iii)]
The $i$-th diagonal entry $b_{i,i}$ of $b$ is given by
\begin{equation}\label{bdiag}
b_{i,i}
=
(-1)^{i+\pi^{-1}(i)}
\frac{
\prod_{(a,i)\in\Inv(\pi^{-1})}(-n_{a,i})
}{
\prod_{(i,b)\in\Inv(\pi^{-1})}n_{i,b}
}.
\end{equation}

\item[(iv)]
The measure
\[
\prod_{(i,j)\in\Inv(\pi^{-1})}du_{i,j}
\]
transforms to
\[
\prod_{(i,j)\in\Inv(\pi^{-1})}
|n_{i,j}|^{j-i-1}\,dn_{i,j}.
\]
\end{enumerate}
\end{thm}
By birationality and (i), $R_w$ restricts to a diffeomorphism
from $(\R^\times)^{|V_w|}$ onto a dense open subset of
$\R^{|V_w|}$ whose complement has measure zero. Thus this birational map provides a valid change of variables
for integrable functions, despite the presence of singularities.
\subsection{Formula for birational map}\label{sec:Rformula}
We give an explicit formula for the birational map $R$ using the combinatorics of the entries of $wn$. We first recall the path notation from \cite{kim2024pt1}. Regard the nonzero entries of $wn$ as vertices of a directed graph, where two
vertices in the same row or column are adjacent when no other nonzero entry
lies between them. The allowed directed edges point upward or to the left. A
path is a directed path in this graph. A family of paths is \emph{disjoint}
when no two paths share an element of $wn$.

\begin{definition}\label{def:path-family}
Let $A$ and $B$ be sets of nonzero entries of $wn$ with
$|A|=|B|=m$. Denote by $\mathcal P(A\to B)$ the collection of sets of $m$ disjoint paths connecting $A$ and $B$. If an entry belongs to both sets, then the entry alone forms a path of length zero. For $\mathbf p\in\mathcal P(A\to B)$ let $u(\mathbf p)$ be the
product of the free variables traversed by the paths, and let
\begin{equation}\label{pathsumdef}
 P(A\to B)=\sum_{\mathbf p\in\mathcal P(A\to B)}u(\mathbf p).
\end{equation}
\end{definition}
\begin{definition}
For each column $j$, let $1_j$ denote the entry $1$ of $wn$ in the $j$-th column. We let $\gamma(1_j)$ denote the rightmost nonzero entry in the row of $1_j$, and let $\rho(1_j)$ denote the product of all nonzero entries in that row.
\end{definition}
For each $n_{a,b}\in V_w$, we assign ``origins" and ``destinations"
corresponding to the variable. Recall that $1_b$ is the entry of $1$
above $n_{a,b}$. We call $1_b$ the ``top destination" of $n_{a,b}$.

\begin{definition}\label{mwna}
The matrix $M_w(n_{a,b})$ denotes the submatrix of $wn$ whose rows
consist of the $\pi^{-1}(b)$-th row through the $\pi^{-1}(a)$-th row, and
whose columns consist of the $b$-th column through the $r$-th column.
\end{definition}
Observe that the top left corner entry of $M_w(n_{a,b})$ is $1_b$ and
the bottom left corner is $n_{a,b}$.

\begin{definition}\label{Ddef}
The set of ``destinations" of $n_{a,b}$, which we denote by
$D(n_{a,b})$, is the set of entries of $1$ in the submatrix
$M_w(n_{a,b})$.
\end{definition}

\begin{definition}\label{Odef}
The set of ``origins" of $n_{a,b}$, which we denote by
$O(n_{a,b})$, is the set consisting of the rightmost nonzero entry of
the bottom row of $M_w(n_{a,b})$, and the rightmost nonzero entries of
the rows of $M_w(n_{a,b})$ that contain a destination of $n_{a,b}$
other than $1_b$.
\end{definition}
We call the origin in the bottom row of $M_w(n_{a,b})$ the ``bottom
origin". For each row that contains a destination of $n_{a,b}$ other
than the top destination, there is also an origin of $n_{a,b}$ which
is not the bottom origin. Thus $D(n_{a,b})$ and $O(n_{a,b})$ are
nonempty and have the same size, hence the collection
${\mathcal P}\bigl(O(n_\alpha)\to D(n_\alpha)\bigr)$ and the polynomial $P\bigl(O(n_\alpha)\to D(n_\alpha)\bigr)$ are well-defined.

\begin{definition}\label{def:calPn}
We let
\[
{\mathcal P}(n_\alpha)
=
{\mathcal P}\bigl(O(n_\alpha)\to D(n_\alpha)\bigr)
\]
and
\[
P(n_\alpha)
=
P\bigl(O(n_\alpha)\to D(n_\alpha)\bigr).
\]
\end{definition}

The formula for the birational map $R$ is given as follows.

\begin{definition}\label{def:Rformula}
For each free variable $n_\a\in V_w$ of $n\in\overline{U}_w$, we let
\begin{equation}\label{defR}
R(n_\a)
=
(-1)^{t_\a}
\frac{P(n_\a)}
{\prod\limits_{1_\mu\in D(n_\alpha)}\rho(1_\mu)},
\quad
t_\a
=
\abs{O(n_\alpha)}-1
=
\abs{D(n_\alpha)}-1.
\end{equation}
We let $R(n)$ be the matrix obtained from $n$ by replacing each $n_\alpha\in V_w$ with $R(n_\alpha)$.
\end{definition}
We also use the notations $u_\alpha=R(n_\alpha)$ and $u=R(n)$.
Thus $wu$ is obtained from $wn$ by replacing each free variable
$n_\alpha$ with $u_\alpha$. We write
\[
u_{a,b}=(wu)_{\pi^{-1}(a),b}.
\]
Hence $u_{a,b}=n_{a,b}$ if $n_{a,b}$ is either $0$ or $1$,
and $u_{a,b}=R(n_{a,b})$ if $n_{a,b}\in V_w$.

\begin{definition}\label{def:hnlevel}
For $1\leq a,b\leq r$, we let $h(a,b)$ denote the number of entries
of $1$ in $wn$ which are below the $a$-th row and to the right of the
$b$-th column, that is,
\[
h(a,b)
=
\abs{
\{1_j\in wn\mid j>b,\ \pi^{-1}(j)>a\}
}.
\]
\end{definition}
If $n_{a,b}\in V_w$, then
$h(\pi^{-1}(a),b)$ equals the number of entries of $1$ which are below
and to the right of $n_{a,b}$.

\begin{definition}\label{def:normdef}
For each nonzero entry $n_{a,b}$ of $wn$, including
$n_{a,a}=1$, we define its ``level" by
\[
\|n_{a,b}\|_w
=
\pi^{-1}(a)+b+h(\pi^{-1}(a),b)-r.
\]
\end{definition}
This grading records how close a free variable $n_{a,b}$ is from the
bottom right corner.

\begin{definition}\label{def:bwi}
We let $B_w(i)\subseteq V_w$ denote the set of free variables of level
$i$.
\end{definition}

\subsection{Relevant Weyl elements}
We now specialize the preceding notation to a relevant Weyl element
\[
w=w(a_1,\ldots,a_k),
\quad
r=a_1+\cdots+a_k.
\]
Let
\[
b_j=\sum_{t=1}^j a_t,
\quad
s_j=r-b_j=a_{j+1}+\cdots+a_k,
\quad
b_0=s_k=0,\quad b_k=s_0=r.
\]
For $1\leq j<i\leq k$, let
\begin{equation}\label{eq:Nij}
N_{i,j}
=
\bigl(n_{s_i+u,s_j+v}\bigr)_{
1\leq u\leq a_i,\,
1\leq v\leq a_j}.
\end{equation}
Then
\[
wn
=
\left(
\begin{array}{cccccc}
0&0&\cdots&0&0&I_{a_1}\\
0&0&\cdots&0&I_{a_2}&N_{2,1}\\
0&0&\cdots&I_{a_3}&N_{3,2}&N_{3,1}\\
\vdots&\vdots&\iddots&\vdots&\vdots&\vdots\\
0&I_{a_{k-1}}&\cdots&N_{k-1,3}&N_{k-1,2}&N_{k-1,1}\\
I_{a_k}&N_{k,k-1}&\cdots&N_{k,3}&N_{k,2}&N_{k,1}
\end{array}
\right).
\]
Thus
\[
V_w
=
\left\{
n_{s_i+u,s_j+v}:
1\leq j<i\leq k,\ 
1\leq u\leq a_i,\ 
1\leq v\leq a_j
\right\}.
\]
These conditions determine $i,j,u,v$ uniquely for each element of $V_w$. Let
\[
A_w
=
\{\alpha=(p,q)\in\Z^2:n_{p,q}\in V_w\},
\]
and write $n_\alpha=n_{p,q}$ for $\alpha=(p,q)\in A_w$. \par
For $1\leq p\leq k$ and $1\leq u\leq a_p$, we have
\[
\pi^{-1}(s_p+u)=b_{p-1}+u.
\]
Consequently, by Definition~\ref{def:normdef}, for $n_\alpha=n_{s_i+u,s_j+v}\in V_w$, with $1\leq j<i\leq k$, $ 
1\leq u\leq a_i$, 
$1\leq v\leq a_j$, we have
\begin{equation}\label{levelgrid}
\begin{aligned}
\|n_{s_i+u,s_j+v}\|_w=
b_{i-1}+u+s_j+v-r =
\sum_{j<t<i}a_t+u+v.
\end{aligned}
\end{equation}
For $\alpha\in A_w$, write
\begin{equation}\label{dalpha}
d_\alpha=\|n_\alpha\|_w-1.
\end{equation}
Then $1\leq d_\alpha\leq r-1$.

The free variables of the form $n_{t,t+1}$ are precisely
\[
n_{s_j,s_j+1},
\quad
1\leq j\leq k-1.
\]
For such $j$, let
\[
M_j=M_w(n_{s_j,s_j+1}).
\]
By Definition~\ref{mwna},
\begin{equation}\label{eq:Mj}
M_j
=
\left(
\begin{array}{ccccc}
I_{a_j}
&N_{j,j-1}&N_{j,j-2}&\cdots&N_{j,1}\\ 
N_{j+1,j}
&N_{j+1,j-1}&N_{j+1,j-2}&\cdots&N_{j+1,1}
\end{array}
\right).
\end{equation}
We refer to the free variables
\begin{equation}\label{eq:uppergrid}
n_{s_j+p,s_{j-1}+q},
\quad
1\leq p\leq a_j,\quad
1\leq q\leq b_{j-1},
\end{equation} contained in $N_{j,j-1},N_{j,j-2},\ldots,N_{j,1}$ as the \emph{upper grid} of $M_j$, and to
\begin{equation}\label{eq:lowergrid}
n_{s_{j+1}+p,s_j+q},
\quad
1\leq p\leq a_{j+1},\quad
1\leq q\leq b_j,
\end{equation}
in $N_{j+1,j},N_{j+1,j-1},\ldots,N_{j+1,1}$ as the \emph{lower grid}. By Definition~\ref{def:normdef}, a variable in either
grid has level $p+q$, so the variables of fixed level form an
antidiagonal. Label the destinations in the identity matrix $I_{a_j}$ by
\begin{equation}\label{eq:deltaj}
\Delta^{(j)}_1,\ldots,\Delta^{(j)}_{a_j},
\end{equation}
from top left to bottom right, and the origins by
\begin{equation}\label{eq:Oj}
 O^{(j)}_1=n_{s_j,r},
 \quad
 O^{(j)}_t=\gamma(\Delta^{(j)}_t),\quad 2\leq t\leq a_j.
\end{equation}
When $j=1$, the upper grid is empty, so $O_t=\Delta^{(1)}_t$ for $t \geq 2$.
Let
\[
\mathcal P_j
=
\mathcal P(n_{s_j,s_j+1})
\]
and
\begin{equation}\label{eq:Dj}
D_j
=
\prod_{1_\mu\in D(n_{s_j,s_j+1})}\rho(1_\mu)
=
\prod_{p=1}^{a_j}
\prod_{q=1}^{b_{j-1}}
n_{s_j+p,s_{j-1}+q}.
\end{equation}
Then \eqref{defR} gives
\begin{equation}\label{R-special}
R(n_{s_j,s_j+1})
=
(-1)^{a_j-1}
\sum_{\mathbf p\in\mathcal P_j}
\frac{u(\mathbf p)}{D_j}.
\end{equation}

\subsection{Change of variables on $\mathcal I_w$}\label{sec:cov}

Write
\[
y=\operatorname{diag}(Y_1,\ldots,Y_r).
\]
Recall that $G=\GL(n,\R)/\R^+$. We may choose a representative of $y$ with $Y_r\in\{\pm1\}$. Since
\[
I_w(-y,\mu,\delta)
=
(-1)^{\sum_{i=1}^r\delta_i}I_w(y,\mu,\delta),
\]
we further assume that $Y_r=1$. We write
\[
y_i=\frac{Y_i}{Y_{i+1}},
\quad 1\leq i\leq r-1.
\]
We first determine the independent coordinates on $Y_w$.
For $1\leq p\leq k$ and $1\leq u<a_p$, we have
\[
w\bigl(I+t e_{s_p+u,s_p+u+1}\bigr)w^{-1}
=
I+t e_{b_{p-1}+u,b_{p-1}+u+1}.
\]
The compatibility condition therefore gives $y_{b_{p-1}+u}=1$. Hence
\begin{equation}\label{Yw-relevant}
y_i=1
\quad
\text{for }
i\notin\{b_1,\ldots,b_{k-1}\},
\end{equation}
and the independent coordinates on $Y_w$ are $y_{b_1},\ldots,y_{b_{k-1}}$. \par 
We now apply the birational change of variables
$u=R(n)$. By Theorem~\ref{biratlthm}, we may write
\[
wu=x(n)b(n),
\quad
b(n)=d(n)l(n),
\]
where $x(n)\in U$, $d(n)\in Y$, and $l(n)\in U^T$. Thus
\[
ywu
=
\bigl(yx(n)y^{-1}\bigr)\bigl(yd(n)\bigr)l(n),
\]
and hence
\[
I_{\mu,\delta}^W(ywu)
=
\psi_I\bigl(yx(n)y^{-1}\bigr)
I_{\mu,\delta}\bigl(yd(n)\bigr).
\]
By Theorem~\ref{biratlthm}(ii),
\[
x(n)_{m,m+1}
=
\sum_{\substack{\alpha\in A_w\\
\|n_\alpha\|_w=m+1}}
\frac1{n_\alpha}.
\]
Therefore
\begin{equation}\label{psi-after-R}
\psi_I\bigl(yx(n)y^{-1}\bigr)
=
e\Bigl(
\sum_{\alpha\in A_w}
\frac{y_{d_\alpha}}{n_\alpha}
\Bigr).
\end{equation}
On the other hand, since the only nonzero superdiagonal entries
are $n_{s_j,s_j+1}$,
$1\leq j\leq k-1$, we have
\begin{equation}\label{psi-u-after-R}
\overline{\psi_I(u)}
=
e\Bigl(
-\sum_{j=1}^{k-1}
R(n_{s_j,s_j+1})
\Bigr).
\end{equation}
We next describe the amplitude, which consists of the power function $I_{\mu,\delta}$ and the Jacobian factor of $R$. For $\alpha=(p,q)\in A_w$, the formula \eqref{bdiag} shows that $n_\alpha$
occurs in the numerator of the $q$-th diagonal entry of $d(n)$ and in the denominator of the $p$-th diagonal entry of
$d(n)$. Its absolute-value exponent in the power function is
therefore
\[
\rho_q+\mu_q-\rho_p-\mu_p,
\]
where $\rho_i=\frac{n+1}{2}-i$.
By Theorem~\ref{biratlthm}(iv), the Jacobian contributes
$q-p-1$, thus the total exponent is
\[
\mu_q-\mu_p-1.
\]
Accordingly, define
\begin{equation}\label{nueta}
\nu_\alpha=\mu_q-\mu_p,
\quad
\eta_\alpha=\delta_q-\delta_p\pmod 2.
\end{equation}
It follows that
\begin{equation}\label{power-jacobian}
I_{\mu,\delta}\bigl(yD(n)\bigr)\,du
=
(-1)^{k_w(\delta)}
I_{\mu,\delta}(y)
\prod_{\alpha\in A_w}
\chi_{\nu_\alpha-1}^{\eta_\alpha}(n_\alpha)\,dn_\alpha,
\end{equation}
where
\begin{equation}\label{kwdelta}
k_w(\delta)
=
\sum_{i=1}^r
\bigl(i+\pi^{-1}(i)\bigr)\delta_i
+
\sum_{\substack{\alpha=(p,q)\in A_w}}
\delta_q.
\end{equation}
Here the first sum records the fixed signs in \eqref{bdiag}, while the
second records the minus sign in the factor $-n_{p,q}$ occurring in
the numerator of the $q$-th diagonal entry of $d(n)$.

Combining \eqref{psi-after-R}, \eqref{psi-u-after-R}, and
\eqref{power-jacobian}, we obtain
\begin{equation}\label{Iw-after-R-before-scaling}
\begin{aligned}
\mathcal I_w(y,\mu,\delta)
&=
(-1)^{k_w(\delta)}I_{\mu,\delta}(y)
\int_{\R^{|A_w|}}
e\Bigl(
\sum_{\alpha\in A_w}
\frac{y_{d_\alpha}}{n_\alpha}
-
\sum_{j=1}^{k-1}R(n_{s_j,s_j+1})
\Bigr) 
\prod_{\alpha\in A_w}
\chi_{\nu_\alpha-1}^{\eta_\alpha}(n_\alpha)\,dn_\alpha .
\end{aligned}
\end{equation}
For $\alpha\in A_w$, write
\begin{equation}\label{lambdaalpha}
\lambda_\alpha=y_{d_\alpha}.
\end{equation}
By \eqref{Yw-relevant}, each $\lambda_\alpha$ is either $1$ or one of
$y_{b_1},\ldots,y_{b_{k-1}}$.

For $\beta\in A_w$, we use the notation
\[
R(x_\beta)
=
R(n_\beta)\Big|_{n_\alpha=x_\alpha,\ \alpha\in A_w}.
\]

\begin{lem}\label{lem:R-scaling}
With $\lambda_\alpha$ as in \eqref{lambdaalpha}, we have
\[
R(n_{s_j,s_j+1})
\Big|_{n_\alpha=\lambda_\alpha x_\alpha}
=
y_{b_j}R(x_{s_j,s_j+1})
\]
for every $1\leq j\leq k-1$.
\end{lem}

\begin{proof}
Fix $j$ and consider a set of disjoint paths
$\mathbf p\in\mathcal P_j$. By Definition~\ref{def:normdef}, the level of each destination
$\Delta_t^{(j)}=n_{s_j+t,s_j+t}=1$ is given by
\[
\|\Delta_t^{(j)}\|_w
=
b_{j-1}+t+s_j+t+(a_j-t)-r=t.
\]
Note that the level decreases by exactly one as a path
moves upward or leftward to the next nonzero entry.
Consequently, a path beginning at level $A$ and ending
at level $B$ traverses exactly one free variable of each
level $L$ with $B<L\leq A$.

The origins have levels
\[
\|O_1^{(j)}\|_w=b_{j+1},\quad
\|O_t^{(j)}\|_w=b_{j-1}+t
\quad(2\leq t\leq a_j).
\]
Since $\lambda_\alpha=y_{\|n_\alpha\|-1}$ and $y_m=1$
unless $m=b_h$ for some $1\leq h\leq k-1$, it suffices
to compare, for each $h$, the number of free variables
of level $b_h+1$ occurring in $u(\mathbf p)$ and $D_j$. \par 
Suppose first that $h<j$. Since every origin has level greater
than $b_h+1$, a path traverses a variable of level $b_h+1$
precisely when its destination is $\Delta_t^{(j)}$ with
$t\leq b_h$. Thus $u(\mathbf p)$ contains exactly
$\min\{a_j,b_h\}$ such variables. On the other hand,
$D_j$ is the product of all variables in the upper grid,
of which exactly $\min\{a_j,b_h\}$ have level $b_h+1$,
since $b_h\leq b_{j-1}$. Hence these contributions cancel.

Next, let $h=j$. The maximum level in the upper grid is
$b_j$, so $D_j$ contains no variable of level $b_j+1$.
Among the origins, only $O_1^{(j)}$ has level at least
$b_j+1$, whereas every destination has level at most
$a_j\leq b_j$. Thus the path beginning at $O_1^{(j)}$
traverses exactly one variable of level $b_j+1$,
and no other path traverses one.

Finally, if $h>j$, every origin has level at most
$b_{j+1}<b_h+1$, and the maximum level in the upper
grid is $b_j$. Hence neither $u(\mathbf p)$ nor $D_j$
contains a variable of level $b_h+1$. \par 
We conclude that for every $\mathbf p\in\mathcal P_j$,
the substitution $n_\alpha=\lambda_\alpha x_\alpha$
contributes exactly one factor $y_{b_j}$ and no other
factor $y_{b_h}$. Hence
\[
\frac{u(\mathbf p)}{D_j}
\Big |_{n_\alpha=\lambda_\alpha x_\alpha}
=
y_{b_j}
\frac{u(\mathbf p)}{D_j}
\Big |_{n_\alpha=x_\alpha}.
\]
Summing over $\mathbf p\in\mathcal P_j$ and using
\eqref{R-special} proves the lemma.
\end{proof}
We now apply the change of variable
$n_\alpha=\lambda_\alpha x_\alpha$ to \eqref{Iw-after-R-before-scaling}. Then $\frac{y_{d_\alpha}}{n_\alpha}
=
\frac1{x_\alpha}$, and
\[
\chi_{\nu_\alpha-1}^{\eta_\alpha}(n_\alpha)\,dn_\alpha
=
\chi_{\nu_\alpha}^{\eta_\alpha}(\lambda_\alpha)
\chi_{\nu_\alpha-1}^{\eta_\alpha}(x_\alpha)\,dx_\alpha.
\]
Define
\begin{equation}\label{Cwdef}
C_w(y,\mu,\delta)
=
(-1)^{k_w(\delta)}
I_{\mu,\delta}(y)
\prod_{\alpha\in A_w}
\chi_{\nu_\alpha}^{\eta_\alpha}(\lambda_\alpha).
\end{equation}
By Lemma~\ref{lem:R-scaling}, we formally obtain
\begin{equation}\label{Iw-factorization}
 \mathcal I_w(y,\mu,\delta)
 =C_w(y,\mu,\delta)\,\mathcal I_w^{(R)}(y,\mu,\delta),
\end{equation}
where
\begin{equation}\label{IwR-after-R}
\begin{aligned}
\mathcal I_w^{(R)}(y,\mu,\delta)
&=
\int_{\R^{|A_w|}}
e\Bigl(
\sum_{\alpha\in A_w}\frac1{x_\alpha}
-
\sum_{j=1}^{k-1}
y_{b_j}R(x_{s_j,s_j+1})
\Bigr)
\prod_{\alpha\in A_w}
\chi_{\nu_\alpha-1}^{\eta_\alpha}(x_\alpha)\,dx_\alpha.
\end{aligned}
\end{equation}
Here, the superscript $(R)$ indicates that the integral is written in the birational coordinates.

\subsection{Properties of birational map}
We establish necessary properties of the monomials appearing in the formula for $R$. \par
For $\mathbf p\in\mathcal P_j$ and for $\alpha\in A_w$, write
\begin{equation}\label{eq:mjp}
m_{j,\mathbf p}
=\frac{u(\mathbf p)}{D_j}\bigg|_{n_\alpha=x_\alpha}.
\end{equation}
By \eqref{R-special}, the oscillatory phase of \eqref{IwR-after-R} can be written as
\begin{equation}\label{eq:Phiw}
\Phi_w(x)
=\sum_{\alpha\in A_w}\frac{1}{x_\alpha}
+\sum_{j=1}^{k-1}(-1)^{a_j}y_{b_j}
\sum_{\mathbf p\in\mathcal P_j}m_{j,\mathbf p}.
\end{equation}
We denote the integrand of \eqref{IwR-after-R} by $F_w^{(R)}$, so
\begin{equation}\label{eq:Fw}
F^{(R)}_w(x,\mu,\delta)
=e^{2\pi i\Phi_w(x)}
\prod_{\alpha\in A_w}\chi_{\nu_\alpha-1}^{\eta_\alpha}(x_\alpha).
\end{equation}
Recall \eqref{eq:Nij}. For $2\leq i\leq k$, let
\[
A_w^{(i)}=\{\alpha=(p,q)\in A_w:s_i<p\leq s_{i-1}\},
\]
so that $A_w^{(i)}$ indexes the free variables in the blocks
$N_{i,1},\ldots,N_{i,i-1}$. Write $A_w^{(1)}=\varnothing$. \par 
For a Laurent monomial $m=\prod_{\alpha\in\A_w} x_\alpha ^{q_\alpha}$, we write $\Exp(m)=(q_\alpha)_{\alpha\in A_w}\in \Z^{|A_w|}$ and call it the exponent vector for $m$. Write
\begin{equation}\label{eq:qjp}q_{j,\mathbf p}=\Exp(m_{j,\mathbf p}).\end{equation}
\begin{lem}
\label{lem:qjp}
Let $\alpha\in A_w^{(i)}$, $1\leq j\leq k-1$, and $\mathbf p\in\mathcal P_j$. Every coordinate of $q_{j,\mathbf p}$ belongs to $\{-1,0,1\}$, and the following hold.
\begin{itemize}
\item[(i)] If $q_{j,\mathbf p}(\alpha)=1$, then $j=i-1$.
\item[(ii)] If $q_{j,\mathbf p}(\alpha)=-1$, then $j=i$. In particular,
there is no such negative occurrence when $i=k$, that is, when $\alpha$ is an index of a free variable in the bottom row block.
\item[(iii)] There exists $\mathbf p'\in\mathcal P_{i-1}$ such that
$q_{i-1,\mathbf p'}(\alpha)=1$.
\end{itemize}
Moreover, for every $\mathbf p \in \mathcal P_j$, there exists $\beta\in A_w^{(j+1)}$ such that $q_{j,\mathbf p}(\beta)=1$.
\end{lem}
\begin{proof}
Recall \eqref{eq:Mj}, \eqref{eq:deltaj}, and \eqref{eq:Oj}. The matrix $M_j$ for $n_{s_j,s_j+1}$ consists of the lower grid whose free variables are indexed by $A_w^{(j+1)}$, and the upper grid whose free variables are indexed by $A_w^{(j)}$. Hence the free variables traversed by $\mathbf p\in\mathcal P_j$ all come from these two sets. Since the paths are pairwise disjoint, $u(\mathbf p)$ is squarefree. Also, the denominator $D_j$ is the product of the free variables in the upper grid.
\par
If a free variable in the lower grid is traversed by $\mathbf p$, then it gives exponent $1$, and if it is not traversed, then it gives exponent $0$. Similarly, if a free variable in the upper grid is traversed by $\mathbf p$, then it is canceled by the denominator $D_j$ and gives exponent $0$, while if it is not traversed, then it gives exponent $-1$. This proves (i) and (ii). Moreover, the path starting from the bottom origin $O^{(j)}_1=n_{s_j,r}$ traverses at least one free variable in the lower grid, so for every $\mathbf p\in\mathcal P_j$ there exists $\alpha\in A^{(j+1)}_w$ such that $q_{j,\mathbf p}(\alpha)=1$. \par
For (iii), note that $\alpha$ indexes a free variable in the lower grid of $M_{i-1}$. We construct $\mathbf p_\alpha\in\mathcal P_{i-1}$ such that
$q_{i-1,\mathbf p_\alpha}(\alpha)=1$ as follows. Starting from the bottom right corner entry
$O^{(i-1)}_1=n_{s_{i-1},r}$, move upward to the row containing $n_\alpha$, then left through $n_\alpha$, upward to the first row of the lower grid, and finally left to the top left corner entry $n_{s_i+1,s_{i-1}+1}$ before proceeding to $\Delta^{(i-1)}_1$. Join the remaining origins $O^{(i-1)}_t$ to their corresponding destinations $\Delta^{(i-1)}_t$ by the horizontal paths in their upper-grid rows. The resulting paths are pairwise disjoint, thus $\mathbf p_\alpha\in\mathcal P_{i-1}$. Since $n_\alpha$ lies in the lower grid, it does not occur in $D_{i-1}$, and therefore
$q_{i-1,\mathbf p_\alpha}(\alpha)=1$.
\end{proof}
Next, we show that the monomials in $\Phi_w$ do not cancel each other and that they are not constant. For $1\leq j\leq k-1$, denote the set of exponent vectors for $m_{j,\mathbf p}$ by
\[
\Lambda_{w,j}=\{q_{j,\mathbf p}:\mathbf p\in\mathcal P_j\}.\]
For each $q\in\Lambda_{w,j}$, write
\begin{equation}\label{eq:kappajq}
\kappa_{j,q}=|\{\mathbf p\in\mathcal P_j:q_{j,\mathbf p}=q\}|. \end{equation} Let $e_\alpha$ denote the vector in $\Z^{|A_w|}$ with $e_\alpha(\alpha)=1$ and $e_\alpha(\beta)=0$ for all $\beta\neq \alpha$. Then $-e_\alpha$ is the exponent vector for $x_\alpha^{-1}$. Since the monomials $m_{j,\mathbf p}$ with a fixed $j$ all have the same coefficient in $\Phi_w$, it suffices to show that the sets $\Lambda_{w,j}$ are pairwise disjoint, and that none of the exponent vectors equal $0$ or $-e_\alpha$.
\begin{lem}
\label{lem:noncancellation}
The sets $\Lambda_{w,j}$ are pairwise disjoint, and none contains
$0$ or a reciprocal exponent $-e_\alpha$.
\end{lem}

\begin{proof}
By the last statement of Lemma~\ref{lem:qjp}, each path exponent has a coordinate $\alpha\in A_w^{(j+1)}$ with $q_{j,\mathbf p} (\alpha)=1$. Therefore none equals $0$ or any $-e_\beta$. Also, the pairwise disjointness of $\Lambda_{w,j}$ follows from part (i) of Lemma~\ref{lem:qjp} and the fact that the sets $A_w^{(j)}$ are pairwise disjoint.
\end{proof}

Define
\begin{equation}\label{eq:Lambdaw}
\Lambda_w
=\{-e_\alpha:\alpha\in A_w\}
\cup\bigcup_{j=1}^{k-1}\Lambda_{w,j}.
\end{equation}

\begin{lem}
\label{lem:positive-weights}
There exist numbers $\tau_{j,\mathbf p}>0$, for
$1\leq j\leq k-1$ and $\mathbf p\in\mathcal P_j$, such that the quantity
\begin{equation}\label{eq:positive-weights}
D_\alpha=\sum_{j=1}^{k-1}\sum_{\mathbf p\in\mathcal P_j}
\tau_{j,\mathbf p}q_{j,\mathbf p}(\alpha)
\end{equation}
is positive for all $\alpha\in A_w$.
\end{lem}

\begin{proof}
Write $n_j=|\mathcal P_j|$. Let $\omega_{k-1}=1$, and choose positive numbers $\omega_j$, $1\leq j\leq k-2$ recursively by
\[
\omega_{j-1}=(n_j+1)\omega_j.
\]
Set $\tau_{j,\mathbf p}=\omega_j$.
Fix $\alpha\in A_w^{(i)}$. By part (iii) of
Lemma~\ref{lem:qjp}, $\alpha$ occurs positively in
at least one set of disjoint paths $\mathbf p\in \mathcal P_{i-1}$.
By parts (i) and (ii), all positive occurrences belong to
$\mathcal P_{i-1}$ and all negative occurrences belong to
$\mathcal P_i$. Hence, for $i<k$, we have
\[
D_\alpha \geq\omega_{i-1}-n_i\omega_i=\omega_i>0.
\]
For $i=k$, there is no negative contribution, so
$D_\alpha\geq\omega_{k-1}>0$.
\end{proof}

\subsection{Index-uniform expression for $R$}
\label{sec:uniform-index}
In this section, we express $R(n_{s_j,s_j+1})$, $1\leq j\leq k-1$, in a form whose indices depend only on the block sizes $(a_1,\ldots,a_k)$. This expression will be used for the Mellin--Barnes representation. Although this is essentially a reindexing and is not necessary for the formula we give, it allows us to state the resulting formula without referring to the combinatorics of disjoint paths. \par
Recall the matrix $M_j=M_w(n_{s_j,s_j+1})$ in \eqref{eq:Mj}. As explained in
Section~\ref{sec:Rformula}, the region occupied by its free variables
can be viewed as a reverse L-shaped grid, where the upper grid has size
$a_j\times b_{j-1}$ and the lower grid has size $a_{j+1}\times b_j$.
We use the origins $O_1,\ldots,O_{a_j}$ and destinations
$\Delta_1,\ldots,\Delta_{a_j}$ from \eqref{eq:Oj} and
\eqref{eq:deltaj}, suppressing the superscript $(j)$. \par
Observe that the path from $O_1$ is the only path that can enter the
lower grid. Once its destination is fixed, the destinations of the
remaining origins are also fixed by disjointness. More precisely, if
$O_1$ is connected to $\Delta_t$, then $O_p$ is connected to
$\Delta_{p-1}$ for $2\leq p\leq t$, while $O_p$ is connected to
$\Delta_p$ for $t<p\leq a_j$. The latter paths must be horizontal.
Thus we first describe the path starting from $O_1$.
\par 
Let $\ell$ be the leftmost column of the lower grid reached by the path from $O_1$, with the columns numbered from left to right. If
$\ell\leq a_j$, the path terminates at $\Delta_\ell$. If
$\ell>a_j$, it continues to the left through $(\ell-a_j)$ entries in the
bottom row of the upper grid and terminates at $\Delta_{a_j}$.
Accordingly, let
\begin{equation}\label{eq:t-o-ell}
 t_\ell=\min(\ell,a_j).
\end{equation}
The path from $O_1$ is connected to $\Delta_{t_\ell}$, and it
traverses the leftmost $(\ell-t_\ell)$ columns of the bottom row of the upper
grid. As we shall see in the parametrization below, the remaining paths can be disjoint only if $\ell\leq b_{j-1}+1$. \par

For a positive integer $m$ and $N\geq0$, let $\Pi_m(N)$ denote the
set of weak compositions of $N$ into $m$ parts, so
\[
\Pi_m(N)=\{(c_1,\ldots,c_m)\in\Z_{\geq0}^m:
 c_1+\cdots+c_m=N\}.
\]
There is a bijection between the paths from $O_1$ to the $\ell$-th
entry in the top row of the lower grid and the set
$\Pi_{a_{j+1}}(b_j-\ell)$, constructed as follows. Let
\[
(\alpha_1,\ldots,\alpha_{a_{j+1}})
 \in\Pi_{a_{j+1}}(b_j-\ell).
\]
Starting from $O_1$, the corresponding path moves left by $\alpha_1$
horizontal steps along the bottom row and then one row upward. It then moves left by $\alpha_2$ steps
and again moves upward. Continuing in this manner, after reaching the
top row, it moves left by the remaining steps and terminates in column
$\ell$.
Conversely, recording the number of horizontal steps in each row gives
the weak composition. Write
\begin{equation}\label{eq:lower-path-columns}
 r_0=b_j,\quad
 r_m=b_j-\sum_{v=1}^{m}\alpha_v
 \quad(1\leq m\leq a_{j+1}).
\end{equation}
Thus $r_{a_{j+1}}=\ell$ and
\[
 b_j=r_0\geq r_1\geq\cdots\geq r_{a_{j+1}}=\ell.
\]
The path traverses the $r_m$-th through the $r_{m-1}$-th columns in the $m$-th row counted from the bottom, moving upward at the $r_m$-th column. \par
The remaining disjoint paths in the upper grid can be described in a similar manner, using weak compositions. However, for these paths, it is more convenient to
record the variables that are \emph{not} traversed by any of the paths. Recall that the paths from $O_p$ with $p>t_\ell$ are horizontal, while those from $O_p$ with $2\leq p\leq t_\ell$ are connected to $\Delta_{p-1}$, one row above $O_p$, and thus move upward precisely once, otherwise proceeding left. We construct the latter paths
successively, starting from $O_{t_\ell}$. Their upward
moves must occur in strictly increasing columns when
the paths are read from bottom to top, in order for them to be disjoint.
\par
For $1\leq m<t_\ell$, consider the path from $O_{t_\ell-m+1}$, which starts in the $(t_\ell-m+1)$-th row of the upper grid, and let $\beta_m$ be the number of entries not traversed between the portion of the path arriving from below and the path starting from $O_{t_\ell-m+1}$. Let $\beta_{t_\ell}$ denote the number of entries not traversed to the right of the paths in the top row. \par
Recall from \eqref{eq:uppergrid} that the upper grid has $b_{j-1}$ columns. The path from $O_1$ occupies the leftmost
$(\ell-t_\ell)$ columns of the bottom row of the upper grid, while $(t_\ell-1)$ additional columns are used for the upward moves of the remaining paths. It follows that
\[\beta_1+\cdots+\beta_{t_\ell}= b_{j-1}-(\ell-t_\ell)-(t_\ell-1)=b_{j-1}-\ell+1.\]
From this, we conclude that
\begin{equation}\label{eq:upper-composition}
 (\beta_1,\ldots,\beta_{t_\ell})
 \in\Pi_{t_\ell}(b_{j-1}-\ell+1).
\end{equation}
Conversely, a weak composition in \eqref{eq:upper-composition} determines these remaining
paths uniquely. To see this, let
\begin{equation}\label{eq:upper-path-columns}
 d_0=\ell-t_\ell,\quad
 d_m=(\ell-t_\ell)+m+\sum_{v=1}^{m}\beta_v,
 \quad 1\leq m\leq t_\ell.
\end{equation}
Then $d_{t_\ell}=b_{j-1}+1$, and
\[
 \ell-t_\ell=d_0<d_1<\cdots<d_{t_\ell}=b_{j-1}+1.
\]
For $1\leq m<t_\ell$, take the path from $O_{t_\ell-m+1}$ to move upward
in column $d_m$. Then the entries which are not traversed in the $(t_\ell-m+1)$-th row of the upper grid are exactly those between the $d_{m-1}$-th and the $d_m$-th column. All rows with
$p>t_\ell$ are traversed by the horizontal paths from $O_p$ to
$\Delta_p$. \par

We have now described every disjoint path family in $\mathcal P_j$, and the above analysis shows that we must have $\ell\leq b_{j-1}+1$. For
$1\leq\ell\leq b_{j-1}+1$, define
\begin{align}
\mathcal R_{j,\ell}
&=\bigl\{(r_1,\ldots,r_{a_{j+1}-1})\in\Z^{a_{j+1}-1}:
 b_j\geq r_1\geq\cdots\geq r_{a_{j+1}-1}\geq\ell\bigr\},
\label{eq:R-index-set}\\
\mathcal D_{j,\ell}
&=\bigl\{(d_1,\ldots,d_{t_\ell-1})\in\Z^{t_\ell-1}:
 \ell-t_\ell<d_1<\cdots<d_{t_\ell-1}\leq b_{j-1}\bigr\}.
\label{eq:D-index-set}
\end{align}
The empty sequence is allowed when $a_{j+1}=1$ or $t_\ell=1$.
Set
\begin{equation}\label{eq:Cj-direct}
\mathcal C_j=\bigsqcup_{\ell=1}^{b_{j-1}+1}
\{\ell\}\times\mathcal R_{j,\ell}\times\mathcal D_{j,\ell},
\quad
Q_{w,j}=\{j\}\times\mathcal C_j,
\quad
Q_w=\bigsqcup_{j=1}^{k-1}Q_{w,j},\quad N=|Q_w|.
\end{equation}
By the above construction, $\mathcal C_j$ parametrizes the sets of disjoint paths in $\mathcal P_j$, and thus $Q_w$ indexes the nonreciprocal terms in the phase. Let us now compute the Laurent monomial associated to $q=(j,\ell,\boldsymbol r,\boldsymbol d)\in Q_w$. \par
Recall that $\boldsymbol r$ represents the free variables in the lower grid of $M_j$ that are traversed by the path from $O_1$. The product of all such variables are given by
\[\prod_{m=1}^{a_{j+1}}
\prod_{v=r_m}^{r_{m-1}} x_{s_j-m+1,s_j+v}.\]
On the other hand, $\boldsymbol d$ represents the free variables in the upper grid of $M_j$ that are not traversed by any of the paths. The product of all such variables are 
\[\prod_{m=1}^{t_\ell}
\prod_{v=d_{m-1}+1}^{d_m-1}
 x_{s_j+t_\ell-m+1,s_{j-1}+v}.\]
Recall from \eqref{eq:Dj} that the denominator $D_j$ is the product of every free variable in the upper grid of $M_j$. The variables in the upper grid that are traversed by a path cancel with the denominator, while the variables that are not traversed occur
with exponent $-1$. Consequently, the Laurent
monomial associated to $q$ is
\begin{equation}\label{eq:direct-monomial-product}
\begin{aligned}
\Bigl(\prod_{m=1}^{a_{j+1}}
\prod_{v=r_m}^{r_{m-1}} x_{s_j-m+1,s_j+v}\Bigr)
\Bigl(\prod_{m=1}^{t_\ell}
\prod_{v=d_{m-1}+1}^{d_m-1}
 x_{s_j+t_\ell-m+1,s_{j-1}+v}^{-1}\Bigr).
\end{aligned}
\end{equation}
Here, an empty product is interpreted as $1$.
For $\alpha\in A_w$, let $e_{q,\alpha}$ be the exponent of $x_\alpha$
in $\mathfrak m_q$, and write
\begin{equation}\label{eq:mq}
 \mathfrak m_q(x)=\prod_{\alpha\in A_w}x_\alpha^{e_{q,\alpha}},
 \quad \gamma_q(y)=(-1)^{a_j}y_{b_j}.
\end{equation}
We let $E$ denote the matrix of size $|A_w|\times |Q_w|$ with entries in $\{-1,0,1\}$ representing the exponents of $x_\alpha$ in the Laurent monomials $\mathfrak m_q$, defined by
\begin{equation}\label{eq:exponent-matrix}
 E=(E_{\alpha, q})_{\alpha\in A_w,\,q\in Q_w},
 \quad E_{\alpha, q}=e_{q,\alpha}.
\end{equation}

\begin{lem}
\label{lem:direct-index-verification}
For every $1\leq j\leq k-1$, the elements of $Q_{w,j}$ correspond
bijectively to the sets of disjoint paths in $\mathcal P_j$. Moreover, the corresponding Laurent monomials are distinct. Thus
\begin{equation}\label{Runiform}
 R(n_{s_j,s_j+1})=(-1)^{a_j-1}
 \sum_{q\in Q_{w,j}}\prod_{\alpha\in A_w}n_\alpha^{e_{q,\alpha}}.
\end{equation}
\end{lem}
\begin{proof}
The bijectivity follows directly from the construction, since for each $\ell$, $\boldsymbol r$ and $\boldsymbol d$ correspond uniquely to the path from $O_1$ and the set of remaining disjoint paths, respectively. Thus $\eqref{Runiform}$ follows from $\eqref{R-special}$.\par 
It remains to show that distinct indices give distinct monomials. By the construction above, the variables with positive exponents uniquely determine $\ell$ and $\boldsymbol r$, while those with negative exponents uniquely determine $\boldsymbol d$. Thus the monomials associated with distinct indices in $Q_{w,j}$ are distinct. This finishes the proof.
\end{proof}
Recall from Lemma~\ref{lem:noncancellation} that the monomials belonging to different $Q_{w,j}$ are distinct. Hence the monomials indexed by $Q_w$ are pairwise distinct. The direct integral is now given by
\begin{equation}\label{IwRymudelta}
\begin{aligned}
 \mathcal I_w^{(R)}(y,\mu,\delta)
 &=\int_{(\R^\times)^{|A_w|}}
 \prod_{\alpha\in A_w}e(x_\alpha^{-1})
 \prod_{q\in Q_w}e\bigl(\gamma_q(y)\mathfrak m_q(x)\bigr)
 \prod_{\alpha\in A_w}
 \chi_{\nu_\alpha-1}^{\eta_\alpha}(x_\alpha)\,dx_\alpha,
\end{aligned}
\end{equation}
using the notation \eqref{eq:mq}.

\section{Oscillatory integrals with exponential polynomial phase}
\label{sec:oscillatory}

\subsection{Van der Corput estimates}\label{sec:vandercorput}
Observe that the phase of the integral $\mathcal I_w^{(R)}(y,\mu,\delta)$ is a linear combination of Laurent monomials, which we can turn into an exponential polynomial by a simple change of variables. The starting point is Lemma~\ref{lem:exp-poly-vdc}, which establishes a van der Corput-type bound on one-dimensional oscillatory integrals with exponential polynomial phase. The proof is a variation of the argument in Section~4 of \cite{TechnauYesha2023}, where a Vandermonde argument and a zero-counting argument are combined with van der Corput lemma for exponential polynomial phases. We then extend this lemma to the multidimensional setting by adding further
geometric inputs on the vectors which represent the phase of the oscillatory integrals.
\par 
First, we state the version of van der Corput lemma \cite[Chapter VIII]{Stein_vandercorput} that we use. For a complex-valued function $\psi$ on an interval $I$, we let $\Var_I(\psi)$ be its total variation,
\[\Var_I(\psi)=\sup_{\substack{N\geq 1 \\ t_0<\cdots<t_N, \, t_j\in I}} \sum_{j=1}^N |\psi(t_j)-\psi(t_{j-1})|,\]
and say that $\psi$ is of bounded variation if $\Var_I(\psi)<\infty$. If $\psi$ is absolutely continuous, we have
\[\Var_I (\psi)=\int_I |\psi'(x)|\,dx.\]
\begin{lem}\label{lem:vdC}
Let $\phi$ be a real-valued smooth function on $(a,b)$, and suppose that either (i) $|\phi^{(k)}(x)|\geq 1$ for all $x\in(a,b)$ for some $k\geq 2$, or (ii) $|\phi'(x)|\geq 1$ for all $x\in(a,b)$ and $\phi'$ is monotone. For case (ii), take $k=1$. Then for every function $\psi:[a,b]\to \C$ of bounded variation and $\lambda>0$, we have 
\[
\Bigl|
\int_a^b e^{i\lambda\phi(x)}\psi(x)\,dx
\Bigr|
\leq
c_k\lambda^{-1/k}
\Bigl(
|\psi(b)|
+
\Var_{[a,b]}(\psi)\Bigr),
\] for some constant $c_k$ depending only on $k$.
\end{lem}
Stein \cite{Stein_vandercorput} states the result for smooth amplitudes; the extension to amplitudes of bounded variation follows immediately by Stieltjes integration by parts. See also \cite{EgorovaDispersion}, Remark 5.2.
\begin{lem}
\label{lem:exp-poly-vdc}
Let $a_1,\ldots,a_M$ be distinct nonzero real numbers, and let $L>0$. There is a constant $C>0$ such that for every function
\[
f(t)=\sum_{j=1}^M b_j e^{a_j t}, \quad b_j \in\R,
\quad A=\max_{1\leq j\leq M}|b_j|\geq1,
\]
every interval $I\subset[-L,L]$, and every function
$\psi: I \to\C$ of bounded variation, we have
\[
\left|
\int_I e^{2\pi if(t)}\psi(t)\,dt
\right|
\leq
CA^{-1/M}
\bigl(|\psi|_\infty+\operatorname{Var}_I(\psi)\bigr).
\]
The constant $C$ depends only on $a_1,\ldots,a_M$ and $L$.
\end{lem}

\begin{proof} 
Write $z_j(t)=b_je^{a_jt}$. The vector $(f'(t),\ldots,f^{(M)}(t))$ is obtained from $(z_1(t),\ldots,z_M(t))$ by the Vandermonde matrix
$(a_j^m)_{1\leq j,m\leq M}$. This matrix is invertible, since
\[
 \det(a_j^m)_{1\leq j,m\leq M}
 =
 \biggl(\prod_{j=1}^M a_j\biggr)
 \prod_{1\leq i<j\leq M}(a_j-a_i)\neq0.
\]
Using the operator norm of the inverse of this Vandermonde matrix, together with the fact that $t\in [-L,L]$, we deduce that there exists $c_0>0$, depending
only on $a_1,\ldots,a_M$ and $L$, such that
\begin{equation}\label{eq:some-derivative-large}
 \max_{1\leq m\leq M}|f^{(m)}(t)|
 \geq c_0A
 \quad(t\in[-L,L]).
\end{equation}
For each $m$, let
\[
 E_m=\{t\in I:|f^{(m)}(t)|\geq c_0A\}.
\]
By \eqref{eq:some-derivative-large}, the sets $E_1,\ldots,E_M$ cover $I$. Note that the boundary of $E_m$ is contained in the zero set of
\[
 f^{(m)}(t)-c_0A
 \quad\text{or}\quad
 f^{(m)}(t)+c_0A.
\]
By \cite[Lemma 4.3]{TechnauYesha2023}, these two exponential polynomials have at most $M$ real zeros. Partition $I$ by the zeros of $f^{(m)}(t)\pm c_0 A$, $1\leq m\leq M$. Then for each interval, there exists an $m$ such that $|f^{(m)}(t)|\geq c_0A$ for every $t$ in the interval. The number of intervals is bounded in terms of $M$. For $m=1$, we divide further the intervals by the zeros of $f''$, so that $f'$ is monotone in each of the intervals. This enables us to use the van der Corput lemma on each interval. By Lemma~\ref{lem:vdC}, on each interval we have
\[
 \left|
 \int e^{2\pi if(t)}\psi(t)\,dt
 \right|
 \ll_m
 A^{-1/m}
 \bigl(\|\psi\|_\infty+\operatorname{Var}(\psi)\bigr).
\]
Since $A\geq1$ and $m\leq M$, we have
$A^{-1/m}\leq A^{-1/M}$. Summing over the partition, the lemma follows.
\end{proof}
\subsection{Bounds for multidimensional oscillatory integrals}
Note that while Lemma~\ref{lem:exp-poly-vdc} establishes a bound on one-dimensional oscillatory integrals, the integral \eqref{IwR-after-R} is multidimensional. Thus we shall extend our result to multidimensional oscillatory integrals by applying the one-dimensional estimate along a suitable family of parallel lines.
\par 
Let $\Lambda=\{q_1,\ldots,q_M\}\subset\R^d$ be a set of nonzero distinct vectors. Choose a rational vector $\xi_0 \in \Q^d$ that satisfies 
\begin{equation} \label{eq:xi} q_i\cdot \xi_0\neq 0, \quad (q_i-q_j)\cdot \xi_0\neq 0\end{equation}
for all $1\leq i,j\leq M$, $i\neq j$. Such a vector exists because any vector $v$ satisfying $q_i\cdot v=0$ or $(q_i-q_j)\cdot v=0$ lies in a finite union of proper hyperplanes, and $\Q^d$ is dense in $\R^d$. Let $\xi=\frac{\xi_0}{\|\xi_0\|}$, and write $H=\xi^\perp$. \par
For a convex compact set $K\subset\R^d$, let $\pi_H(K)$ denote the
projection of $K$ onto $H$. For $z\in\pi_H(K)$, write
\[
 I_{K,z}=\{t\in\R:z+t\xi\in K\},
\]
so that $z+I_{K,z}\xi$ is the line segment in $K$, parallel to $\xi$ and passing through $z$. The convexity of $K$ ensures that each $I_{K,z}$ is an interval. Finally, for $A:\R^d\to\C$ and $m\in\Z^d$, define $A_{m,z}:I_{K,z}\to \C$ by
\begin{equation}\label{eq:amzt}
 A_{m,z}(t)=A(m+z+t\xi),
\end{equation}
and define
\[
 \mathcal V_{\xi,m,K}(A)
 =\sup_{z\in\pi_H(K)}\Bigl(
 \sup_{t\in I_{K,z}}|A_{m,z}(t)|
 +\Var_{I_{K,z}}(A_{m,z})\Bigr).
\]

\begin{lem}\label{lem:localized-decay}
Let $\boldsymbol c=(c_1,\ldots,c_M)\in(\R^\times)^M$, and
\[
 \Phi_{\boldsymbol c}(v)=\sum_{j=1}^M c_j e^{q_j\cdot v}.
\]
Fix $\phi\in C_c^\infty(\R^d)$, and let
$K=\operatorname{conv}(\operatorname{supp}\phi)$. For
$m\in\Z^d$, $\nu\in\C^d$, and $A:\R^d\to\C$, write
\[
 T_{A,m}(\boldsymbol c,\nu)
 =\int_{\R^d}\phi(v-m)A(v)
 e^{2\pi i\Phi_{\boldsymbol c}(v)}e^{\nu\cdot v}\,dv,
\]
and
\[
 H_{\boldsymbol c}(m)=\max\Bigl\{0,
 \max_{1\leq j\leq M}\bigl(q_j\cdot m+\log|c_j|\bigr)\Bigr\}.
\]
Then for each $a_0>0$, there exists a constant $C>0$ such that
\begin{equation}\label{eq:localized-decay}
 |T_{A,m}(\boldsymbol c,\nu)|
 \leq C(1+\|\nu\|)\mathcal V_{\xi,m,K}(A)
 e^{\Re\nu\cdot m}e^{-H_{\boldsymbol c}(m)/M},
\end{equation}
whenever $\|\Re\nu\|\leq a_0$ and $\mathcal V_{\xi,m,K}(A)<\infty$. The constant depends only on $q_1,\ldots,q_M$, $\xi$, $\phi$, and $a_0$, and is uniform in $m$, $\boldsymbol c$, $A$, and $\nu$.
\end{lem}

\begin{proof}
For $1\leq j\leq M$, write $\lambda_j=q_j\cdot\xi$. Then by the choice of $\xi$, each $\lambda_j$ is nonzero and they are pairwise distinct. Let $m\in\Z^d$ and $z\in\pi_H(K)$. Write
\[v=m+z+t\xi, \quad t\in I_{K,z}.\] 
The phase along this line segment is
\begin{equation}\label{eq:sliced-phase}
 \Phi_{\boldsymbol c}(v)
 =\sum_{j=1}^M b_j(m,z)e^{\lambda_j t},
 \quad b_j(m,z)=c_je^{q_j\cdot(m+z)}.
\end{equation}
Since $z$ ranges over the fixed compact set $\pi_H(K)$, we have
\[
 \max_j|b_j(m,z)|\asymp
 \exp\Bigl(\max_j(q_j\cdot m+\log|c_j|)\Bigr),
\]
uniformly in $m$, $z$, and $\boldsymbol c$. In particular, we have
\[
 \max\{1,\max_j|b_j(m,z)|\}\asymp e^{H_{\boldsymbol c}(m)}.
\]
Recall \eqref{eq:amzt}, and write
\[
 \alpha_m(v)=\phi(v-m)A(v)e^{\nu\cdot v}.
\]
From the standard estimate
\begin{equation}\label{eq:Varineq}
\Var_I(fg)\leq\sup_{t\in I}|f(t)|\Var_I(g)+\sup_{t\in I}|g(t)|\Var_I(f),
\end{equation}
together with the fact that $\phi$ is smooth and compactly supported,
we obtain
\[
 \mathcal V_{\xi,m,K}(\alpha_m)
 \leq C_1(1+\|\nu\|)\mathcal V_{\xi,m,K}(A)
 e^{\Re\nu\cdot m},
\]
where $C_1$ depends on $a_0$ and $\phi$.
If $\max_j|b_j(m,z)|\ge1$, then by Lemma~\ref{lem:exp-poly-vdc}
applied on $I_{K,z}$, we have
\[
\Bigl|\int_{I_{K,z}}\alpha_m(m+z+t\xi)
 e^{2\pi i\Phi_{\boldsymbol c}(m+z+t\xi)}\,dt\Bigr|
 \leq C_2(1+\|\nu\|)\mathcal V_{\xi,m,K}(A)
 e^{\Re\nu\cdot m}\Bigl(\max_j|b_j(m,z)|\Bigr)^{-1/M}
\]
where $C_2>0$ depends on $a_0$, $\phi$, and $\Lambda$.
If $\max_j|b_j(m,z)|<1$, the same estimate follows from
the trivial bound, since $I_{K,z}$ has bounded length. Combining the two cases gives
\[
\Bigl|\int_{I_{K,z}}\alpha_m(m+z+t\xi)
 e^{2\pi i\Phi_{\boldsymbol c}(m+z+t\xi)}\,dt\Bigr|
 \leq C_3(1+\|\nu\|)\mathcal V_{\xi,m,K}(A)
 e^{\Re\nu\cdot m}e^{-H_{\boldsymbol c}(m)/M}.
\]
Finally, since $\xi$ is a unit vector and $H=\xi^\perp$,
writing $\R^d=H\oplus\R\xi$ gives $dv=dz\,dt$. Therefore,
\[
\begin{aligned}
|T_{A,m}(\boldsymbol c,\nu)|
&\leq \int_{\pi_H(K)}
\Bigl|
\int_{I_{K,z}}
\alpha_m(m+z+t\xi)
e^{2\pi i\Phi_{\boldsymbol c}(m+z+t\xi)}\,dt
\Bigr|dz\\
&\leq
C(1+\|\nu\|)
\mathcal V_{\xi,m,K}(A)
e^{\Re\nu\cdot m-H_{\boldsymbol c}(m)/M}.
\end{aligned}
\]
This finishes the proof.
\end{proof}
Next, to obtain estimates for integrals over the entire domain $\R^d$, we use the geometry of the Newton polytope associated to the phase. The use of Newton polyhedra in the systematic study of oscillatory integrals dates back to the foundational work of Varchenko \cite{varchenko1976newton}. Our approach is also similar in spirit to that of Kim \cite{kim2023sublevel}, who uses
Newton polyhedra together with a decomposition of the integration domain to study the convergence and decay
of oscillatory integrals. \par
For the next lemma, we consider the case where $0\in\operatorname{int}\operatorname{conv}(\Lambda)$. Then there exists a $\rho>0$ such that $B(0,\rho)\subset \operatorname{conv}(\Lambda)$, and such $\rho$ satisfies
\begin{equation}\label{eq:rho}
\max_j q_j\cdot u\geq \rho \|u\|
\end{equation}
for every $u\in\R^d$. As we shall see, this property is a key to establishing bounds on oscillatory integrals of interest.
\begin{lem}\label{lem:global-oscillatory-convergence}
Let $\Phi_{\boldsymbol c}$, $\phi$, and $K$ be as in
Lemma~\ref{lem:localized-decay}. Assume further that
$0\in\operatorname{int}\operatorname{conv}(\Lambda)$, and
\[\sum_{m\in\Z^d}\phi(v-m)=1.\]
Choose $\rho>0$ such that $\max_jq_j\cdot u\geq\rho\|u\|$ for all $u\in\R^d$.
Let $A:\R^d\to\C$ satisfy
\[
 \mathcal V_{\xi,m,K}(A)\leq C_A
\]
for all $m\in\Z^d$. For $\nu\in\C^d$ with $\|\Re\nu\|<\rho/(2M)$, define
\[
 J_A(\boldsymbol c,\nu)
 =\sum_{m\in\Z^d}T_{A,m}(\boldsymbol c,\nu).
\] 
Then the series $J_A(\boldsymbol c,\nu)$ satisfies the following properties.
\begin{itemize}
    \item [(i)] the series converges absolutely and locally uniformly in $\nu$, and satisfies
\begin{equation}\label{eq:amplitude-bound-general}
 |J_A(\boldsymbol c,\nu)|
 \leq C C_A(1+\|\nu\|).
\end{equation}
\item[(ii)] If $A$ is independent of $\nu$, then
$J_A(\boldsymbol c,\nu)$ is holomorphic in $\nu$.
\item[(iii)] If $A_j:\R^d\to\C$ is a sequence of functions such that $A_j\to A$ almost everywhere and
$\mathcal V_{\xi,m,K}(A_j)\leq C_A$ for all $j$ and $m$, then
$J_{A_j}(\boldsymbol c,\nu)\to J_A(\boldsymbol c,\nu)$,
locally uniformly in $\nu$.
\end{itemize} 
For any compact set $Q\subset(\R^\times)^M$, the constant in (i) can be
chosen uniformly for $\boldsymbol c\in Q$, and the convergence in (iii) is also uniform in $\boldsymbol c\in Q$.
\end{lem}

\begin{proof}
By the choice of $\rho>0$, we have
\[
 H_{\boldsymbol c}(m)
 \geq \rho\|m\|+\min_j\log|c_j|.
\]
Let $\kappa=\rho/M-\|\Re\nu\|>\rho/(2M)$.
Lemma~\ref{lem:localized-decay} therefore gives
\begin{equation}\label{eq:TAmbound}
 |T_{A,m}(\boldsymbol c,\nu)|
 \leq C_1 C_A(1+\|\nu\|)e^{-\kappa\|m\|}.
\end{equation}
Summing over $m\in\Z^d$ proves absolute convergence
and \eqref{eq:amplitude-bound-general}. Since $1+\|\nu\|$ is bounded on compact sets, the convergence is locally uniform in $\nu$. Since $\min _j \log |c_j|$ is uniformly bounded in a compact subset of $(\R^\times)^M$, the constants $C_1$ and $C_2$ can be chosen uniformly in $\boldsymbol c\in Q$. This proves (i). \par
The holomorphicity statement, (ii), is a direct consequence of local uniformity of the convergence stated in (i) and the fact that each $T_{A,m}(\boldsymbol c,\nu)$ is entire
in $\nu$. Finally, by dominated convergence, each
$T_{A_j,m}(\boldsymbol c,\nu)$ converges to
$T_{A,m}(\boldsymbol c,\nu)$, locally uniformly
in $\nu$ and uniformly for $\boldsymbol c\in Q$.
The uniform summable bound \eqref{eq:TAmbound}
then proves (iii).
\end{proof}

\section{Convergence of the direct integral}\label{sec:conv}
In this section, we provide a rigorous interpretation of $\mathcal I_w (y,\mu,\delta)$ as a convergent oscillatory integral. For this, we first specify the meaning of
conditional convergence for integrals over $\R^{|A_w|}$. We use rectangular truncations and take the limits separately on
each orthant, in Pringsheim's sense
(see \cite{Moricz2012convergence}).
\begin{definition}
\label{def:rectangular-conv}
Let $F$ be locally integrable on $(\R^\times)^{|A_w|}$,
with coordinates $x=(x_\alpha)_{\alpha\in A_w}$.
For vectors $\boldsymbol{\varepsilon}
=(\varepsilon_\alpha)_{\alpha\in A_w}
\in\{\pm1\}^{|A_w|}$, $\boldsymbol r=(r_\alpha)_{\alpha\in A_w}$, and
$\boldsymbol T =(T_\alpha)_{\alpha\in A_w}$
with $0<r_\alpha<T_\alpha$, write
\[
B_{\boldsymbol{\varepsilon}}(\boldsymbol r, \boldsymbol T)
=\left\{
x\in(\R^\times)^{|A_w|}:
r_\alpha\leq\varepsilon_\alpha x_\alpha\leq T_\alpha
\text{ for every }\alpha\in A_w
\right\}.
\]
We say that the integral of $F$ over $\R^{|A_w|}$ converges if for every $\boldsymbol{\varepsilon}\in\{\pm1\}^{|A_w|}$ the limit
\begin{equation}\label{eq:LeF}
L_{\boldsymbol{\varepsilon}}(F)=\lim_{\substack{r_\alpha\to 0^+,\;T_\alpha\to\infty\\
 \alpha\in A_w}}
\int_{B_{\boldsymbol{\varepsilon}}(\boldsymbol r,\boldsymbol T )}F(x)\,dx
\end{equation}
exists. In this case, we define
\[
\int_{\R^{|A_w|}}
F(x)\,dx =\sum_{\boldsymbol{\varepsilon}\in\{\pm1\}^{|A_w|}}
L_{\boldsymbol{\varepsilon}}(F).
\]
We call the convergence conditional if the integral of $|F|$ does not converge.
\end{definition}
Throughout the section, we fix
\[
w=w(a_1,\ldots,a_k)\ne1,\quad
y\in Y_w,\quad
\delta\in(\Z/2\Z)^n,\quad
d=|A_w|>0.
\]
The result concerns tempered principal-series parameters, $\mu\in \C^n$, $\sum_i \mu_i=0$, with $\Re \mu_i=0$ for all $i$. However, as our proof of DIRC uses holomorphicity in the parameter $\mu$, we work in a tube around the set of tempered parameters, given by
\begin{equation}\label{eq:Ta}
\mathcal T_a
=\{\mu\in\C^n:\sum_{i}\mu_i=0, \, \|\Re \mu\|<a\},
\end{equation}
for $a>0$. We also write
\begin{equation}\label{eq:CCa}
 \mathcal C=\Bigl\{\mu\in\mathbb C^n:
       \sum_i\mu_i=0,\quad
       \operatorname{Re}\mu_1<\cdots<\operatorname{Re}\mu_n\Bigr\},
 \quad \mathcal C_a=\mathcal C\cap\mathcal T_a.
\end{equation} \par We first prove the convergence of the integral $\mathcal I_w^{(R)}$ for $\mu\in \mathcal T_a$ with sufficiently small $a>0$, and then prove the convergence of the original integral $\mathcal I_w$
for $\mu\in \mathcal C_a$, where it satisfies \eqref{Iw-factorization} there. This gives the holomorphic continuation of $\mathcal I_w$ for $\mu\in \mathcal T_a$. Finally, we show that this value agrees with the Bessel kernel $K_w$, whenever it admits the Whittaker integral interpretation  \eqref{eq:Kwtildedef} and \eqref{eq:Kwdef}.
\subsection{Convergence of the integral $\mathcal I_w^{(R)}$}
\label{sec:IwRconv}
In this section, we prove convergence of
$\mathcal I_w^{(R)}$ given in \eqref{IwR-after-R}. For this, we apply a logarithmic change of variables $x_\alpha\mapsto \pm e^{v_\alpha}$ to $\mathcal I_w^{(R)}$ to write the oscillatory phase as an exponential polynomial and apply the results in Section~\ref{sec:vandercorput}. \par 
Recall \eqref{eq:LeF}, \eqref{eq:Phiw}, and \eqref{eq:Fw}. Observe that $F^{(R)}_w$ is integrable on any $B_{\boldsymbol{\varepsilon}}(\boldsymbol r,\boldsymbol T )$. Fix $\boldsymbol{\varepsilon}$, $\boldsymbol{r}$, $\boldsymbol{T}$ as in Definition~\ref{def:rectangular-conv}, and write
\begin{equation}\label{eq:IerT}
I_{\boldsymbol{\varepsilon}}(\boldsymbol{r},\boldsymbol{T})=\int_{B_{\boldsymbol{\varepsilon}}(\boldsymbol r,\boldsymbol T )}F^{(R)}_w(x, \mu,\delta)\,dx=\int_{B_{\boldsymbol{\varepsilon}}(\boldsymbol r,\boldsymbol T )}e^{2\pi i\Phi_w(x)}
\prod_{\alpha\in A_w}\chi_{\nu_\alpha-1}^{\eta_\alpha}(x_\alpha)\, dx.\end{equation}
Let \[B_+(\boldsymbol{r},\boldsymbol{T})=\{
x\in(\R^\times)^{|A_w|}:
r_\alpha\leq x_\alpha\leq T_\alpha\}.\]
Applying the change of variables $x_\alpha\mapsto \varepsilon_\alpha x_\alpha$, we obtain
\[I_{\boldsymbol{\varepsilon}}(\boldsymbol{r},\boldsymbol{T})=\Bigl(\prod_{\alpha\in A_w} \varepsilon_\alpha^{\eta_\alpha}\Bigr)\int_{B_+(\boldsymbol{r},\boldsymbol{T})} e^{2\pi i\Phi_w(\boldsymbol{\varepsilon}x)}
\prod_{\alpha\in A_w} x_\alpha ^{\nu_\alpha-1} \, dx,\]
with the convention $\boldsymbol{\varepsilon}x=(\varepsilon_\alpha x_\alpha)_{\alpha\in A_w}$.
Next, we apply the change of variable $x_\alpha\mapsto e^{v_\alpha}$. This gives
\begin{equation}\label{eq:IerTlog}I_{\boldsymbol{\varepsilon}}(\boldsymbol{r},\boldsymbol{T})=\Bigl(\prod_{\alpha\in A_w} \varepsilon_\alpha^{\eta_\alpha}\Bigr)\int_{D(\boldsymbol{r},\boldsymbol{T})} e^{2\pi i\Phi_w((\varepsilon_\alpha e^{v_\alpha})_\alpha)}
e^{\nu\cdot v}\,dv,\end{equation}
where $\nu=(\nu_\alpha)_{\alpha\in A_w}$ and 
\[D(\boldsymbol{r},\boldsymbol{T})=\prod_{\alpha\in A_w
} [\log(r_\alpha),\log(T_\alpha)].\] Observe that
\begin{equation}\label{eq:Phiworthant}
\Phi_w((\varepsilon_\alpha e^{v_\alpha})_\alpha)
=\sum_{q\in\Lambda_w}c_{q,\boldsymbol \varepsilon}e^{q\cdot v},
\end{equation}
where
\[c_{q,\boldsymbol \varepsilon}=\begin{cases}
 \varepsilon_\alpha &\text{if } q=-e_\alpha \\ 
(-1)^{a_j}\bigl(\prod_{\alpha\in A_w}\varepsilon_\alpha^{q_\alpha}\bigr)y_{b_j} \kappa_{j,q}
& \text{if } q\in \Lambda_{w,j}
\end{cases}\]
with $\kappa_{j,q}$ given by \eqref{eq:kappajq}.
This writes $I_{\boldsymbol\varepsilon}(\boldsymbol{r},\boldsymbol{T})$ into an oscillatory integral with exponential polynomial phase. We shall use the results of Section~\ref{sec:vandercorput} to prove convergence of the limit as $r_\alpha\to 0^+$ and $T_\alpha\to\infty$. For this, the next step is to show that the Newton polytope of $\Phi_w$ contains the origin in its interior. 

\begin{lem}
\label{lem:zeroinconv}
We have
$0\in\operatorname{int}\operatorname{conv}(\Lambda_w)$.
\end{lem}

\begin{proof}
Let $\tau_{j,\mathbf p}>0$ and $D_\alpha>0$ be as defined in Lemma~\ref{lem:positive-weights}. We have
\begin{equation}\label{eq:positive-relation}
\sum_{j,\mathbf p}\tau_{j,\mathbf p}q_{j,\mathbf p}
+\sum_{\alpha\in A_w}D_\alpha(-e_\alpha)=0.
\end{equation}
All coefficients are positive. Dividing by the
sum of the coefficients, we deduce that $0\in \operatorname{conv}(\Lambda_w)$. Suppose, for a contradiction, that $0$ is not an interior point. Then there exists a nonzero vector $v$ such that $q\cdot v\ge0$ for all
$q\in\Lambda_w$. Taking the scalar product of
\eqref{eq:positive-relation} with $v$ expresses zero as a sum
of nonnegative terms with positive weights. Each term must vanish.
In particular, $(-e_\alpha)\cdot v=0$ for every $\alpha$, which implies $v=0$. This is a contradiction. This finishes the proof.
\end{proof}
Write $d=|A_w|$. Choose $\rho>0$ such that \begin{equation}\label{eq:rholambdaw}B(0,\rho)\subset \operatorname{conv}(\Lambda_w),\end{equation} and choose $\xi_0$ satisfying \eqref{eq:xi} for $q_i,q_j\in \Lambda_w$. Write $\xi=\frac{\xi_0}{\|\xi_0\|}$. Fix a nonnegative function $\phi\in C_c^\infty(\R^d)$ that satisfies
\begin{equation}\label{eq:lattice-partition}
\sum_{m\in\Z^d}\phi(v-m)=1,
\end{equation}
and write $K=\operatorname{conv}(\operatorname{supp}\phi)$.
For a function $A:\R^d\to\C$, let
\begin{equation}\label{eq:JemuA}
\mathcal J_{\boldsymbol{\varepsilon},\mu}(A)
=\sum_{m\in\Z^d}\int_{\R^d}
\phi(v-m)A(v)e^{2\pi i\Phi_w((\varepsilon_\alpha e^{v_\alpha})_\alpha)}
e^{\nu \cdot v}\,\prod_{\alpha\in A_w}dv_\alpha.
\end{equation}
The next proposition gives sufficient conditions for its convergence.
\begin{prop}
\label{prop:muTabound}
Suppose that $A:\R^d\to\C$ satisfies
\begin{equation}\label{eq:uniform-variation-A}
\mathcal V_{\xi,m,K}(A)\leq C_A
\end{equation}
for all $m\in\Z^d$. Then there exists $a>0$, depending only on $w$, such that the series $\mathcal J_{\boldsymbol{\varepsilon},\mu}(A)$ converges absolutely and locally uniformly for
$\mu\in\mathcal T_a$, where
\[
\mathcal T_a
=\{\mu\in\C^n:\sum_{i}\mu_i=0, \, \|\Re \mu\|<a\}.
\]
For such $\mu$, we have
\begin{equation}\label{eq:amplitude-bound}
|\mathcal J_{\boldsymbol{\varepsilon},\mu}(A)|
\leq CC_A(1+\|\mu\|)
\end{equation}
for some $C>0$. If $A$ is independent of $\mu$, then $\mathcal J_{\boldsymbol{\varepsilon},\mu}(A)$ is holomorphic in $\mu\in \mathcal T_a$.
\end{prop}

\begin{proof}
Recall from \eqref{nueta} that each $\nu_\alpha$ is linear in
$\mu\in\C^n$. Let $\rho>0$ be chosen as in
\eqref{eq:rholambdaw}, and let $M=|\Lambda_w|$.
We may choose $a>0$ sufficiently small so that
$\|\Re\nu\|<\rho/(2M)$ for every
$\mu\in\mathcal T_a$. The proposition now follows from Lemma~\ref{lem:global-oscillatory-convergence}, applied to the phase \eqref{eq:Phiworthant}.
\end{proof}

We now have every ingredient to establish the convergence of the integral $\mathcal I_w^{(R)} (y,\mu,\delta)$.
\begin{prop}
\label{prop:IwR-convergence}
Let $\mu\in\mathcal T_a$, with $a>0$
as in Proposition~\ref{prop:muTabound}. Then
$\mathcal I_w^{(R)}(y,\mu,\delta)$ converges in the sense of
Definition~\ref{def:rectangular-conv}, and
\begin{equation}\label{eq:IwR-Jemu}
\mathcal I_w^{(R)}(y,\mu,\delta)
=
\sum_{\boldsymbol\varepsilon\in\{\pm1\}^{|A_w|}}
\Bigl(\prod_{\alpha\in A_w} \varepsilon_\alpha^{\eta_\alpha}\Bigr)
\mathcal J_{\boldsymbol{\varepsilon},\mu}(1).
\end{equation}
The integral $\mathcal I_w^{(R)}$ is holomorphic in $\mu\in \mathcal{T}_a$. If $\mu\in\C^n$ is tempered, then the convergence is conditional.
\end{prop}
\begin{proof}
Fix an orthant $\boldsymbol\varepsilon$. Recall from
\eqref{eq:IerT} and \eqref{eq:IerTlog} that
\[
I_{\boldsymbol{\varepsilon}}(\boldsymbol{r},\boldsymbol{T})=\int_{B_{\boldsymbol{\varepsilon}}(\boldsymbol r,\boldsymbol T )}F^{(R)}_w(x,\mu,\delta)dx=
\Bigl(\prod_{\alpha\in A_w} \varepsilon_\alpha^{\eta_\alpha}\Bigr)\int_{D(\boldsymbol{r},\boldsymbol{T})} e^{2\pi i\Phi_w((\varepsilon_\alpha e^{v_\alpha})_\alpha)}
e^{\nu\cdot v}dv.
\]
Let $\bone_{D(\boldsymbol r, \boldsymbol T )}$ be the characteristic function for $D(\boldsymbol r, \boldsymbol T)$. We insert
\[
\sum_{m\in\Z^d}\phi(v-m)=1
\]
inside the integral, and write
\[
\begin{aligned}
I_{\boldsymbol{\varepsilon}}(\boldsymbol{r},\boldsymbol{T})&=\Bigl(\prod_{\alpha\in A_w} \varepsilon_\alpha^{\eta_\alpha}\Bigr)
\sum_{m\in\Z^d}
\int_{D(\boldsymbol r, \boldsymbol T )}
\phi(v-m)
e^{2\pi i\Phi_w((\varepsilon_\alpha e^{v_\alpha})_\alpha)}
e^{\nu\cdot v}\prod_{\alpha\in A_w}dv_\alpha \\
&=\Bigl(\prod_{\alpha\in A_w} \varepsilon_\alpha^{\eta_\alpha}\Bigr)
\mathcal J_{\boldsymbol{\varepsilon},\mu}
\bigl(\bone_{D(\boldsymbol r, \boldsymbol T )}\bigr).
\end{aligned}
\]
Here, the interchange of the sum and the integral is justified by the fact that $D(\boldsymbol r, \boldsymbol T )$ is bounded, so only finitely many terms occur in this sum. Observe that it follows immediately from Proposition~\ref{prop:muTabound} that $\mathcal J_{\boldsymbol{\varepsilon},\mu}
(1)$ converges absolutely. We shall show that $\mathcal J_{\boldsymbol{\varepsilon},\mu}
\bigl(\bone_{D(\boldsymbol r, \boldsymbol T )}\bigr)$ converges to $\mathcal J_{\boldsymbol{\varepsilon},\mu}
(1)$ as $r_\alpha\to 0^+$, $T_\alpha\to \infty$.

Since the intersection of $D(\boldsymbol r, \boldsymbol T )$ with each line parallel to
$\xi$ is an interval, we have
\[
\mathcal V_{\xi,m,K}
\bigl(\bone_{D(\boldsymbol r, \boldsymbol T )}\bigr)\leq 3.
\]
As $r_\alpha\to0^+$ and $T_\alpha\to\infty$, the characteristic functions $\bone_{D(\boldsymbol r, \boldsymbol T )}$ converge to $1$ almost everywhere. Thus, Lemma~\ref{lem:global-oscillatory-convergence}(iii) gives
\[
\mathcal J_{\boldsymbol{\varepsilon},\mu}
\bigl(\bone_{D(\boldsymbol r, \boldsymbol T )}\bigr)
\longrightarrow
\mathcal J_{\boldsymbol{\varepsilon},\mu}(1).
\]
We conclude that
\[
L_{\boldsymbol{\varepsilon}} (F^{(R)}_w)=\Bigl(\prod_{\alpha\in A_w} \varepsilon_\alpha^{\eta_\alpha}\Bigr)\mathcal J_{\boldsymbol{\varepsilon},\mu}(1),
\]
using the notation from \eqref{eq:LeF}. Summing over the finitely many orthants, we obtain
\eqref{eq:IwR-Jemu}. By Proposition~\ref{prop:muTabound}, each $\mathcal J_{\boldsymbol{\varepsilon},\mu}(1)$ is holomorphic in $\mu\in \mathcal T_a$. From this, holomorphy of $\mathcal I_w^{(R)}(y,\mu,\delta)$ follows. Finally, if $\mu$ is tempered, then $\Re\nu=0$, so the absolute value of
the integrand in the integral over $v_\alpha$ is $1$. Therefore the integral fails to be absolutely convergent.
\end{proof}

\subsection{Convergence of the original integral}
\label{sec:Iwconv}
Now, we turn to the original integral \eqref{direct-integral-formal}. Let $a>0$ be chosen as in Proposition~\ref{prop:muTabound}. Definition~\ref{def:rectangular-conv} requires the integrand to be
locally integrable, which does not necessarily hold in the original
coordinates for every $\mu\in\mathcal T_a$. We therefore consider an open subset $\mathcal C_a\subset \mathcal T_a$ defined in \eqref{eq:CCa}, and prove
that if $\mu\in\mathcal C_a$ then the integral $\mathcal I_w$ converges in the sense of
Definition~\ref{def:rectangular-conv} and satisfies
\[
\mathcal I_w(y,\mu,\delta)
=
C_w(y,\mu,\delta)\mathcal I_w^{(R)}(y,\mu,\delta).
\]
Since the previous section shows that
$C_w(y,\mu,\delta)\mathcal I_w^{(R)}(y,\mu,\delta)$ is holomorphic in $\mu$
on $\mathcal T_a$, this gives the holomorphic continuation of
$\mathcal I_w$ to $\mathcal T_a$. We write
\begin{equation}\label{eq:Fmu}
 F_w(u,\mu,\delta)=I^W_{\mu,\delta}(ywu)\overline{\psi_I(u)}
\end{equation}
to denote the integrand of the original integral.
\begin{lem}
\label{lem:local-integrability}
If $\mu\in\mathcal C$, then $F_w(u,\mu,\delta)$ is locally integrable.
\end{lem}

\begin{proof}
On the open Schubert cell $U(\R)YU(\R)^T$, the Whittaker-like function $I^W_{\mu,\delta}$ agrees with the Whittaker distribution described in
\cite[Section~2]{KimWhittakerII}, in the
realization of the principal series induced from a character of the
lower triangular Borel subgroup. In particular, $I^W_{\mu,\delta}$ is the kernel
appearing in the Jacquet integral. It is known, for example by \cite[Theorem 15.4.1]{wallachII}, that if $\mu\in \mathcal C$ then $I^W_{\mu,\delta}(ywu)$
is locally integrable as a function of $u\in U(\R)$. Note that the set $\mathcal C$ is the usual
convergence range for Jacquet integrals. \par 
Let $V_1\subset\overline U_w(\R)$ be compact. Then for any compact set $V_2\subset U_w(\R)$ of positive measure, we have 
\[
\int_{V_2}\int_{V_1}
 \left|I^W_{\mu,\delta}(ywhu)\right|\,du\,dh<\infty.
\]
By \eqref{psiy-def} and the compatibility condition \eqref{compatibility}, we have
\[
I^W_{\mu,\delta}(ywhu)
=
\psi_I(h)I^W_{\mu,\delta}(ywu), \quad h\in V_2.
\]
Therefore
\[
\operatorname{vol}(V_2)
\int_{V_1}
 \left|I^W_{\mu,\delta}(ywu)\right|\,du<\infty.
\]
Since $|\psi_I(u)|=1$, the integrand in
\eqref{direct-integral-formal} is locally integrable.
\end{proof}
Recall from Section~\ref{sec:cov} that $\mathcal I_w^{(R)}$ is obtained from $\mathcal I_w$ by applying the change of variables $u_\alpha\mapsto R(n_\alpha)$ and then $n_\alpha=\lambda_\alpha x_\alpha$, with $\lambda_\alpha$ defined by \eqref{lambdaalpha}. After that, we apply the logarithmic change of variables to $x_\alpha$ in Section~\ref{sec:IwRconv}. Accordingly, for each sign vector $\boldsymbol\omega\in\{\pm1\}^{|A_w|}$, denote its associated orthant by
\[
\mathcal O_{\boldsymbol\omega}
=
\{x\in(\R^\times)^{|A_w|}:
\operatorname{sgn}(x_\alpha)=\omega_\alpha\}.
\]
For $x=(x_\alpha)_{\alpha\in A_w}\in\mathcal O_{\boldsymbol\omega}$, write
\[
x_\alpha=\omega_\alpha e^{v_\alpha},
\quad
n_\alpha=\lambda_\alpha\omega_\alpha e^{v_\alpha},
\]
and write
\begin{equation}\label{eq:romegav}
r_{\boldsymbol\omega}(v_\alpha)
=
R(n_\alpha)
\Big|_{n_\beta=\lambda_\beta\omega_\beta e^{v_\beta},
\ \beta\in A_w}.
\end{equation}
Thus $r_{\boldsymbol\omega}(v_\alpha)$ gives the change of variables for $x_\alpha$ on the orthant $\mathcal O_{\boldsymbol\omega}$. For a rectangle
\[
E=\prod_{\alpha\in A_w}E_\alpha,
\]
define
\begin{equation}\label{eq:AEomega}
A_{E,\boldsymbol\omega}(v)
=
\prod_{\alpha\in A_w}
\bone_{E_\alpha}\bigl(r_{\boldsymbol\omega}(v_\alpha)\bigr).
\end{equation}
Starting with the cutoff $\bone_E$ in $u$-coordinates, we make the successive changes of variables $u_\alpha=R(n_\alpha)$, $n_\alpha=\lambda_\alpha x_\alpha$, and $x_\alpha=\omega_\alpha e^{v_\alpha}$ on each orthant $\mathcal O_{\boldsymbol \omega}$. The resulting cutoff in the $v$-coordinates is precisely $A_{E,\boldsymbol\omega}$.
\begin{lem}
\label{lem:AEomegavariation}
There exists a constant $C>0$ such that
\[
\mathcal V_{\xi,m,K}(A_{E,\boldsymbol\omega})\leq C
\]
for every rectangle
\[
E=\prod_{\alpha\in A_w}E_\alpha\subset\R^{|A_w|},
\]
every $\boldsymbol\omega\in\{\pm1\}^{|A_w|}$, and every
$m\in\Z^{|A_w|}$. The intervals $E_\alpha$ may be bounded or
unbounded. The constant $C$ is independent of $E$, $\boldsymbol\omega$, and
$m$.
\end{lem}

\begin{proof}
Recall the definition \eqref{eq:Lambdaw} of $\Lambda_w$, and the choice of a vector $\xi=\xi_0/\|\xi_0\|$ described below \eqref{eq:rholambdaw}. Up to scaling, we assume $\xi_0\in\Z^{|A_w|}$. On a line
$v=v_0+t\xi$ parallel to $\xi$, write
\[
v_\beta=v_\beta^0+t\xi_\beta,\quad \beta\in A_w.
\]
Set $s=e^{t/\|\xi_0\|}$. Recall \eqref{defR}, and for each $\alpha\in A_w$ write $R(n_\alpha)$ as the finite sum
\[
R(n_\alpha)
=
\sum_{\kappa\in S_\alpha}
c_{\alpha,\kappa}
\prod_{\beta\in A_w}n_\beta^{\kappa_\beta},
\]
where $S_\alpha\subset \Z^{|A_w|}$, and $\kappa_\beta\in \{-1,0,1\}$ for all $\beta\in A_w$. It follows that
\[
r_{\boldsymbol\omega}(v_\alpha)
=
\sum_{\kappa\in S_\alpha}
c_{\alpha,\kappa}
\prod_{\beta\in A_w}
\Bigl((\lambda_\beta\omega_\beta)^{\kappa_\beta}
e^{\kappa_\beta v_\beta}\Bigr).
\]
Check that if $v$ is on the line $v_0+t\xi$, then each term is a constant multiple of
\[
e^{t\sum_\beta\kappa_\beta\xi_\beta}
=
s^{\sum_\beta\kappa_\beta(\xi_0)_\beta}.
\]
Since the exponent of $s$ is an integer, $r_{\boldsymbol\omega}(v_\alpha)$ is a Laurent polynomial in $s$.
Moreover, its possible exponents belong to a fixed finite set depending
only on $R$ and $\xi$. Therefore, after multiplication by a fixed power of $s$, an equation $r_{\boldsymbol\omega}(v_\alpha)=c$ with any $c\in\R$ becomes a polynomial whose degree depends only on the map $R$ and the fixed vector $\xi$. \par 
Since each face
of the rectangle $E$ satisfies $u_\alpha=c$ where $c$ is an endpoint of the interval $E_
\alpha$, the value of
$A_{E,\boldsymbol\omega}$ can change along the line $v=v_0+t\xi$ only when $
r_{\boldsymbol\omega}(v_\alpha)=c$ for some $\alpha\in A_w$ and $c \in \partial E_\alpha$. Unless $r_{\boldsymbol\omega}(v_\alpha)$ is constant on the line
$v_0+t\xi$, this equation has only finitely many solutions on the line,
with the number of solutions bounded by the degree of the polynomial. On the other hand, if $r_{\boldsymbol\omega}(v_\alpha)$ is constant on $v_0+t\xi$, then the
variation of
$\bone_{E_\alpha}\bigl(r_{\boldsymbol\omega}(v_\alpha)\bigr)$ is zero along the line. Since $A_{E,\boldsymbol\omega}$ is a product of finitely many such characteristic functions, its total variation along the line is uniformly bounded. Thus,
\[
\mathcal V_{\xi,m,K}(A_{E,\boldsymbol\omega})\leq C,
\]
for some $C>0$ whose value is independent of $E$, $\boldsymbol\omega$, and $m$.
\end{proof}
\begin{thm}
\label{thm:Iwconvergence}
For $\mu\in\mathcal C_a$, the original integral $\mathcal I_w (y,\mu,\delta)$ defined in \eqref{direct-integral-formal} converges, and satisfies 
\[
\mathcal I_w(y,\mu,\delta)
=
C_w(y,\mu,\delta)\mathcal I_w^{(R)}(y,\mu,\delta).\]
\end{thm}

\begin{proof}
Fix $\mu\in\mathcal C_a$ and a rectangle
$E=B_{\boldsymbol\varepsilon}(\boldsymbol r,\boldsymbol T )$. Write \[E=\prod_{\alpha\in A_w} E_\alpha, \quad E_\alpha=[\min(\varepsilon_\alpha r_\alpha, \varepsilon_\alpha T_\alpha),\max(\varepsilon_\alpha r_\alpha, \varepsilon_\alpha T_\alpha)].\]
We apply the successive changes of variables $u_\alpha=R(n_\alpha)$ and $n_\alpha=\lambda_\alpha x_\alpha$. Then, considering each orthant $\mathcal O_{\boldsymbol \omega}$ separately, we write $x_\alpha=\omega_\alpha e^{v_\alpha}$, as described in \eqref{eq:romegav}. By Lemma~\ref{lem:local-integrability}, $|F_w|$ is
integrable over $E$. Thus the resulting integral converges absolutely, and we can insert the partition
of unity \eqref{eq:lattice-partition} and interchange
the sum and the integral. Using the notation \eqref{eq:JemuA} and \eqref{eq:AEomega},
we obtain
\[
\begin{aligned}
\int_E F_w(u,\mu,\delta)\,du
&=C_w(y,\mu,\delta)
\sum_{\boldsymbol\omega\in\{\pm1\}^{|A_w|}}
\Bigl(\prod_{\alpha\in A_w}\omega_\alpha^{\eta_\alpha}\Bigr)
\int_{\R^{|A_w|}}
A_{E,\boldsymbol\omega}(v)
e^{2\pi i\Phi_w((\omega_\alpha e^{v_\alpha})_\alpha)}
e^{\nu\cdot v}\,dv\\
&=C_w(y,\mu,\delta)
\sum_{\boldsymbol\omega\in\{\pm1\}^{|A_w|}}
\Bigl(\prod_{\alpha\in A_w}\omega_\alpha^{\eta_\alpha}\Bigr)
\mathcal J_{\boldsymbol\omega,\mu}
(A_{E,\boldsymbol\omega}).
\end{aligned}
\]
Let
\[
A_{\boldsymbol\varepsilon,\boldsymbol\omega}(v)
=
\prod_{\alpha\in A_w}
\bone_{(0,\infty)}
\bigl(\varepsilon_\alpha
r_{\boldsymbol\omega}(v_\alpha)\bigr).
\]
Then
\[
A_{E,\boldsymbol\omega}(v)
\longrightarrow
A_{\boldsymbol\varepsilon,\boldsymbol\omega}(v)
\]
almost everywhere on $\R^{|A_w|}$ as
$r_\alpha\to0^+$ and $T_\alpha\to\infty$.
By Lemma~\ref{lem:AEomegavariation}, there exists
a constant $C>0$, independent of $E$,
$\boldsymbol\omega$, and $m$, such that
\[
\mathcal V_{\xi,m,K}(A_{E,\boldsymbol\omega})
\leq C.
\]
Thus Lemma~\ref{lem:global-oscillatory-convergence}(iii)
gives
\[
\lim_{\substack{r_\alpha\to0^+,\;T_\alpha\to\infty\\
\alpha\in A_w}}
\mathcal J_{\boldsymbol\omega,\mu}
(A_{E,\boldsymbol\omega})
=
\mathcal J_{\boldsymbol\omega,\mu}
(A_{\boldsymbol\varepsilon,\boldsymbol\omega}),
\]
from which
\[
L_{\boldsymbol\varepsilon}(F_w)
=
C_w(y,\mu,\delta)
\sum_{\boldsymbol\omega\in\{\pm1\}^{|A_w|}}
\Bigl(\prod_{\alpha\in A_w}
\omega_\alpha^{\eta_\alpha}\Bigr)
\mathcal J_{\boldsymbol\omega,\mu}
(A_{\boldsymbol\varepsilon,\boldsymbol\omega})
\]
follows. Finally, observe that for every $\boldsymbol\omega$,
we have
\[
\sum_{\boldsymbol\varepsilon\in\{\pm1\}^{|A_w|}}
A_{\boldsymbol\varepsilon,\boldsymbol\omega}(v)=1
\]
almost everywhere in $\R^{|A_w|}$.
Together with Proposition~\ref{prop:IwR-convergence},
we conclude that
\[
\begin{aligned}
\mathcal I_w(y,\mu,\delta)
&=\sum_{\boldsymbol\varepsilon\in\{\pm1\}^{|A_w|}}
L_{\boldsymbol\varepsilon}(F_w)\\
&=C_w(y,\mu,\delta)
\sum_{\boldsymbol\omega\in\{\pm1\}^{|A_w|}}
\Bigl(\prod_{\alpha\in A_w}
\omega_\alpha^{\eta_\alpha}\Bigr)
\mathcal J_{\boldsymbol\omega,\mu}(1)\\
&=C_w(y,\mu,\delta)
\mathcal I_w^{(R)}(y,\mu,\delta).
\end{aligned}
\]
This finishes the proof.
\end{proof}
Since $C_w(y,\mu,\delta) \mathcal I_w^{(R)}(y,\mu,\delta)$ is holomorphic in
$\mu\in\mathcal T_a$, this identity on $\mathcal C_a$ gives the
holomorphic continuation of $\mathcal I_w$ to $\mathcal T_a$. For $\mu\in\mathcal T_a$, we henceforth denote by
$\mathcal I_w(y,\mu,\delta)$ this unique holomorphic continuation, 
\begin{equation}\label{eq:Iwnewdef}
    \mathcal I_w(y,\mu,\delta)
 =C_w(y,\mu,\delta)\mathcal I_w^{(R)}(y,\mu,\delta).
\end{equation}
At tempered parameters this notation initially denotes the continued
value, so the original integrand need not satisfy the local-integrability
hypothesis of Definition~\ref{def:rectangular-conv}.
\section{Direct integral representation of Bessel kernels}
\label{sec:DIRC}
In this section, we show that $\mathcal{I}_w(y)$ equals the
Bessel kernel $K_w$ whenever $K_w$ admits the Whittaker
integral representation \eqref{eq:Kwtildedef}--\eqref{eq:Kwdef2}. This proves the Direct Integral Representation Conjecture (DIRC). \par 
Recall from \eqref{Uw-def} the definition of $U_w$ and $\overline{U}_w$. Since \[U=U_w \overU_w=\overU_w U_w,\] for every $u\in \overU_w$ and $x\in U$ there exist unique $h\in U_w$ and $v\in \overU_w$ such that $ux=hv$. For $x\in U$, we define $P_x: \overU_w\to \overU_w$ defined by $u\mapsto v$. For a relevant Weyl element, this map has the following elementary
property.
\begin{lem}\label{lem:Px}
    Let $w=w(a_1,\ldots,a_k)$ be a relevant Weyl element of size $n=a_1+\cdots +a_k$. Then for every $x\in U$ and $u\in \overU_w$, each entry of the matrix $P_x(u)\in \overU_w$ is a polynomial in the entries of $x$ and $u$ of degree at most $n$. For a fixed $x\in U$, every entry of $P_x(u)$ is a polynomial of degree at most $1$ in the entries of $u$.
\end{lem}
\begin{proof}
We may write a matrix $m\in U$ as a block matrix $(m_{ij})_{1\leq i,j\leq k}$, where $m_{ij}$ is a matrix of size $a_{k+1-i}\times a_{k+1-j}$. Observe that $m\in U_w$ if each diagonal block $m_{jj}$ is a unipotent upper triangular matrix and $m_{ij}=0$ for every $i\neq j$, and $m\in \overline U_w$ if each $m_{jj}$ is an identity matrix of size $a_{k+1-j}$. \par Let $x=(x_{ij})_{1\leq i,j\leq k}\in U$. Let $D(x)=\operatorname{diag}(x_{11},\ldots,x_{kk})\in U_w$. Then for every $u\in \overline U_w$, we have
\[ux=D(x) \bigl( D(x)^{-1} u x\bigr),\]
and since $(ux)_{jj}=x_{jj}$, the matrix $D(x)^{-1} ux$ is an element of $\overline U_w$. Therefore \[P_x(u)=D(x)^{-1} ux.\]
Since the entries of $(x_{jj})^{-1}$ are polynomials in the entries of $x$ of degree at most $a_{k+1-j}-1$, the lemma follows immediately.
\end{proof}
Check that
\begin{equation}\label{eq:Pxinverse}
    P_{x^{-1}}(u)=D(x) ux^{-1},
\end{equation}
thus $P_x$ and $P_{x^{-1}}$ are inverse to each other.
Since the free entries of $\overU_w$ are indexed by $\alpha\in A_w$, we write
$P_{x,\alpha}(u)$ to denote the $\alpha$-th entry of $P_x(u)$. When $\overU_w$ is identified with $\R^d$ with $d=|A_w|$ via the free
entries $u=(u_\alpha)_{\alpha\in A_w}$, the function $P_x$ is regarded as a polynomial from $\R^d$ to $\R^d$. Recall from \eqref{eq:romegav} the notation $r_{\boldsymbol\omega}$ which records the change of variables for $x\in \mathcal O_{\boldsymbol\omega}$. For $ v\in \R^d$, let $u_{\boldsymbol\omega}(v)$ denote the matrix in $\overU_w$ such that $(u_{\boldsymbol\omega}( v))_\alpha=r_{\boldsymbol\omega}(v_\alpha)$ for each $\alpha\in A_w$. \par 
For a rectangle \[E=\prod_{\alpha\in A_w} E_\alpha,\]
where each $E_\alpha$ is an interval, possibly unbounded, and for $x\in U$, define
\begin{equation}\label{eq:Aewxdef}A_{E,\boldsymbol\omega,x}(v)=\prod_{\alpha\in A_w} \bone_{E_\alpha}\Bigl(P_{x^{-1},\alpha}\bigl(u_{\boldsymbol\omega}(v)\bigr)\Bigr).\end{equation}
Recall \eqref{eq:JemuA}. We define
\begin{equation}\label{eq:JmuEx}
\begin{aligned}
 J_\mu(E,x)=C_w(y,\mu,\delta)
 \sum_{\boldsymbol\omega\in\{\pm1\}^d}
 \Bigl(\prod_{\alpha\in A_w}\omega_\alpha^{\eta_\alpha}\Bigr)
 \mathcal J_{\boldsymbol \omega,\mu}
\bigl(A_{E,\boldsymbol\omega,x}\bigr).
 \end{aligned}
\end{equation}
When $x=1$, the function $A_{E,\boldsymbol\omega,x}$ agrees with $A_{E,\boldsymbol\omega}$ defined in \eqref{eq:AEomega}. The translation by $x$ is needed when we open the Jacquet integral.
\begin{lem}\label{lem:JmuExbound}
Let $a>0$ be chosen as in Proposition~\ref{prop:muTabound}, $E$ be a possibly unbounded rectangle
\[E=\prod_{\alpha\in A_w} E_\alpha,\] and $x\in U$. Then the
function $J_\mu(E,x)$ is holomorphic in $\mu\in\mathcal T_a$, and
there exists a constant $C>0$ such that
\begin{equation}\label{eq:JmuExbound}
 |J_\mu(E,x)|\leq C(1+\|\mu\|)
\end{equation}
for all $\mu\in\mathcal T_a$. The constant $C$ can be chosen independent of $E$ and $x$. If $E$ is bounded and $\mu\in\mathcal C\cap\mathcal T_a$, we have
\[
 J_\mu(E,x)
 =
 \int_{\R^d}
 F_w(u,\mu,\delta)\,
 \bone_E\bigl(P_{x^{-1}}(u)\bigr)\,du.\]
\end{lem}
\begin{proof}
The proof closely follows that of Lemma~\ref{lem:AEomegavariation}. Consider the vector $\xi_0\in\Z^d$, its normalization $\xi$, and the line $v=v_0+t\xi$ as in there, and set $s=e^{t/\|\xi_0\|}$. By Lemma~\ref{lem:Px}, the entries $P_{x^{-1},\alpha}\bigl(u_{\boldsymbol\omega}(v)\bigr)$ are Laurent polynomials in $s$, with degrees bounded independently of $v_0,x,\boldsymbol \omega$. By the same argument as in the proof of
Lemma~\ref{lem:AEomegavariation}, this gives
\begin{equation}\label{eq:VAewxbound}
 \mathcal V_{\xi,m,K}(A_{E,\boldsymbol\omega,x})\leq C
\end{equation}
uniformly in $E,x,m,\boldsymbol\omega$. The holomorphy of $J_\mu(E,x)$ in $\mu\in \mathcal T_a$ and \eqref{eq:JmuExbound} follow immediately from Proposition~\ref{prop:muTabound}. \par
Now, suppose that $E$ is bounded and
$\mu\in\mathcal C\cap\mathcal T_a$. Then the closure of $P_x(E)$ is compact, hence Lemma~\ref{lem:local-integrability} implies that
$|F_w|$ is integrable on the support of $\bone_E(P_{x^{-1}}(u))$. Applying the same changes of
variables as in the proof of Theorem~\ref{thm:Iwconvergence} gives
\[
J_\mu(E,x)
=
\int_{\overU_w}
F_w(u,\mu,\delta)\bone_E(P_{x^{-1}}(u))\,du.
\]
This finishes the proof.
\end{proof}
\begin{lem}\label{lem:JmuExlimit}
For every $\mu\in\mathcal T_a$ and
$\boldsymbol\varepsilon\in\{\pm1\}^d$, we have
\begin{equation}\label{eq:JmuBxlimit}
\lim_{\substack{r_\alpha\to0^+,\;T_\alpha\to\infty\\
\alpha\in A_w}}
J_\mu\bigl(B_{\boldsymbol\varepsilon}(\boldsymbol r,\boldsymbol T ),x\bigr)
=
J_\mu(\mathcal O_{\boldsymbol\varepsilon},x).
\end{equation}
Furthermore, we have
\[
\sum_{\boldsymbol\varepsilon\in\{\pm1\}^d}
J_\mu(\mathcal O_{\boldsymbol\varepsilon},x)
=
\mathcal I_w(y,\mu,\delta).
\]
\end{lem}
\begin{proof}
For each $\boldsymbol\varepsilon\in\{\pm1\}^d$, we have $A_{B_{\boldsymbol\varepsilon}(\boldsymbol r,\boldsymbol T ),
\boldsymbol\omega,x}(v)
\to
A_{\mathcal O_{\boldsymbol\varepsilon},\boldsymbol\omega,x}(v)$ almost everywhere on $\R^d$ as
$r_\alpha\to0^+$ and $T_\alpha\to\infty$. Thus \eqref{eq:JmuBxlimit} follows directly from \eqref{eq:VAewxbound} and Lemma~\ref{lem:global-oscillatory-convergence}(iii).

By \eqref{eq:Aewxdef}, we have
\[
A_{\mathcal O_{\boldsymbol\varepsilon},\boldsymbol\omega,x}(v)
=
\prod_{\alpha\in A_w}
\bone_{(0,\infty)}\Bigl(\varepsilon_\alpha
P_{x^{-1},\alpha}\bigl(u_{\boldsymbol\omega}(v)\bigr)\Bigr).
\]
Since $P_x$ and $P_{x^{-1}}$ are inverse to each other,
each $P_{x^{-1},\alpha}$ is a nonzero polynomial in the
entries of $u$, whose zero set has measure zero.
By the change of variables $u=u_{\boldsymbol\omega}(v)$
and Theorem~\ref{biratlthm}, we deduce that
\[
\sum_{\boldsymbol\varepsilon\in\{\pm1\}^d}
A_{\mathcal O_{\boldsymbol\varepsilon},\boldsymbol\omega,x}(v)=1
\]
for almost every $v\in\R^d$.
Summing the function $J_\mu(\mathcal O_{\boldsymbol\varepsilon},x)$
over $\boldsymbol\varepsilon$, the second statement of
the lemma follows from \eqref{eq:JmuEx} and
\eqref{eq:Iwnewdef}.
\end{proof}

To apply the preceding estimates to Whittaker functions, we first
construct functions whose restrictions to $U$ have an integrable
majorant, uniformly in $\mu$. Write \begin{equation}\label{eq:KM} K=O(n), \quad M=K\cap Y.\end{equation} For $m\in M$, write
$\chi_\delta(m)=\prod_{i=1}^n m_{ii}^{\delta_i}$.
Let $q:K\to\C$ be a smooth function satisfying
\begin{equation}\label{eq:qproperty}
q(km)=\chi_\delta(m)q(k),\quad k\in K,\ m\in M.
\end{equation}
The space of smooth functions on $K$ satisfying this
property is a representation of $K$ under left translation,
given by $(\pi(k_0)q)(k)=q(k_0^{-1}k)$. We say that $q$ is $K$-finite if the linear span of the functions
$\pi(k_0)q$, $k_0\in K$ is finite-dimensional. \par
For each $\mu$, we define $\phi_{\mu,\delta}:G\to\C$
by
\begin{equation}\label{eq:phiqextension}
\phi_{\mu,\delta}(kb)
=I_{-\mu,\delta}
\bigl(\operatorname{diag}(b_{11},\ldots,b_{nn})\bigr)q(k),
\end{equation}
where $k\in K$, $b\in B_{-}$, and $I_{-\mu,\delta}$ is defined by \eqref{power-function}. Since $G=KB_{-}$ and $K\cap B_{-}=M$, $\phi_{\mu,\delta}$ is well-defined. In particular,
$\phi_{\mu,\delta}|_K=q$ is independent of $\mu$. \par 
For $\mu\in\mathcal C$, define
\begin{equation}\label{eq:Jacquet-pairing}
 \begin{aligned}
 W_{\phi_{\mu,\delta}}(g)
   &=\int_U\psi_I(x)\phi_{\mu,\delta}(g^{-1}x)\,dx\\
   &=\int_U I^W_{\mu,\delta}(gx)\phi_{\mu,\delta}(x)\,dx.
 \end{aligned}
\end{equation}
These integrals converge absolutely, locally uniformly in $g$ and
$\mu\in\mathcal C$. For fixed smooth $q$, $W_{\phi_{\mu,\delta}}$ extends holomorphically in $\mu$ to $\{\mu\in\C^n:\sum_i\mu_i=0\}$\cite[Theorem~15.4.1]{wallachII}. We call $W_{\phi_{\mu,\delta}}$ the Whittaker function associated to $\phi_{\mu,\delta}$.
\begin{lem}\label{lem:integrable-vector}
After decreasing $a>0$, for every tempered $\mu_0$
there exists a smooth $K$-finite function $q$ satisfying
$q(km)=\chi_\delta(m)q(k)$ and a function $H\in L^1(U)$ such that the functions $\phi_{\mu,\delta}$ defined by \eqref{eq:phiqextension} satisfy
\[
|\phi_{\mu,\delta}(x)|\leq H(x)
\]
for all $x\in U$ and $\mu\in\mathcal T_a$, and
$W_{\phi_{\mu,\delta}}(1)\ne0$ at $\mu=\mu_0$.
\end{lem}

\begin{proof}
For $k\in K$, define
\[
\Delta_j(k)=
\det k_{\{j+1,\ldots,n\},\{j+1,\ldots,n\}},
\quad
P(k)=\prod_{j=1}^{n-1}\Delta_j(k)^2.
\]
The function $P$ is $K$-finite and right $M$-invariant.
Writing $x=k(x)a(x)n_-(x)$ for $x\in U$, where
$a(x)=\operatorname{diag}(a_1(x),\ldots,a_n(x))$,
we have
\[
\Delta_j(k(x))=\prod_{i=1}^j a_i(x)\in(0,1],
\quad
P(k(x))=\prod_{i=1}^n a_i(x)^{2\rho_i}.
\]
Since $-\rho\in\mathcal C$, the absolute convergence
of the Jacquet integral at $-\rho$ gives
\[
\int_U \prod_{i=1}^n a_i(x)^{2\rho_i}\,dx<\infty.
\]
Choose $a>0$ so that
$|\operatorname{Re}(\mu_j-\mu_{j+1})|<1$
on $\mathcal T_a$. Observe that if $q$ satisfies $q(k)=P(k) \widetilde{q}(k)$ for some smooth function $\widetilde{q}$ on $K$ satisfying $\widetilde{q}(km)=\chi_\delta(m)\widetilde{q}(k)$, then the function $\phi_{\mu,\delta}$ associated to $q$ satisfies
\[
\begin{aligned}
|\phi_{\mu,\delta}(x)|
&=\prod_{i=1}^n
a_i(x)^{3\rho_i-\Re \mu_i}
|\widetilde{q}(k(x))|\leq \|\widetilde{q}\|_\infty
\prod_{i=1}^n a_i(x)^{2\rho_i}
\end{aligned}
\]
for $x\in U$. Letting $H$ be the rightmost term gives the desired integrable function on $U$. \par
For fixed tempered $\mu_0$, consider
\[
L(\widetilde q)=\int_U \psi_I(x)
\prod_{i=1}^n a_i(x)^{3\rho_i-\mu_{0,i}}
\widetilde q(k(x))\,dx.
\]
By Hadamard's inequality, we have
\[
\prod_{i=1}^n a_i(x)^{\rho_i}
=\prod_{j=1}^{n-1}\Delta_j(k(x))\leq 1.
\]
From this, we obtain
\begin{equation}\label{eq:Lqbound}
|L(\widetilde q)|
\leq \|\widetilde q\|_\infty
\int_U\prod_{i=1}^n a_i(x)^{2\rho_i}\,dx
<\infty.
\end{equation}
The map $x\mapsto k(x)M$ identifies $U$ with
an open subset of $K/M$. Let $\eta\in C_c^\infty(U)$ be a nonzero and nonnegative function, and define
\[
\widetilde{q}_0(k(x)m)=
\chi_\delta(m)\overline{\psi_I(x)}
\prod_{i=1}^n a_i(x)^{\mu_{0,i}-3\rho_i}
\eta(x),
\quad m\in M.
\]
The matrices $k(x)m$ with $x\in U$ and $m\in M$ form an open subset of $K$. Since $\eta$ has compact support, extending $\widetilde{q}_0$ by zero outside of this subset gives a smooth function on $K$ of
parity $\delta$. Moreover, we have
\[
L(\widetilde{q}_0)=\int_U\eta(x)\,dx>0.
\]
By the Peter--Weyl theorem, $K$-finite functions of parity $\delta$
are dense in the space of continuous
functions of that parity with respect to the supremum norm. Thus, by \eqref{eq:Lqbound}, there exists a
smooth $K$-finite function $\widetilde{q}$ with $L(\widetilde{q})\neq 0$. \par
Finally, define $q$ by $q(k)=P(k)\widetilde{q}(k)$. Then $q$ is $K$-finite and has the required
parity. Moreover,
\[
\int_U\psi_I(x)\phi_{\mu,\delta}(x)\,dx
\]
is holomorphic on $\mathcal T_a$ and agrees with
$W_{\phi_{\mu,\delta}}(1)$ on $\mathcal C\cap\mathcal T_a$.
Hence the equality holds throughout $\mathcal T_a$,
and $W_{\phi_{\mu,\delta}}(1)=L(\widetilde q)\neq 0$ at $\mu=\mu_0$.
\end{proof}
When $P$ is viewed as a matrix coefficient of a finite-dimensional representation of $K$, the construction
in the above lemma is similar to that in
\cite{wallach2006holomorphic}, which uses matrix coefficients of finite-dimensional representations to shift the inducing
parameters of principal series representations in order to
establish the holomorphic continuation of Jacquet integrals.
\begin{thm}
\label{thm:BesselkernelIw}
Let $\phi_{\mu,\delta}$ be defined by
\eqref{eq:phiqextension}, with $q$ chosen as in
Lemma~\ref{lem:integrable-vector}.
Then the integral
\begin{equation}\label{eq:Whitint}
\int_{\overline{U}_w}
W_{\phi_{\mu,\delta}}(ywu)
\overline{\psi_I(u)}\,du
\end{equation}
converges in the sense of
Definition~\ref{def:rectangular-conv}
for every $\mu\in\mathcal T_a$, and satisfies
\begin{equation}\label{eq:DIRCidentity}
\int_{\overline{U}_w}
W_{\phi_{\mu,\delta}}(ywu)
\overline{\psi_I(u)}\,du
=
\mathcal I_w(y,\mu,\delta)
W_{\phi_{\mu,\delta}}(1).
\end{equation}
\end{thm}
\begin{proof}
First suppose that $\mu\in\mathcal C_a$ and
$E\subset\overline{U}_w\cong \R^d$ is a bounded rectangle.
By \eqref{eq:Jacquet-pairing}, Fubini's theorem gives
\[
\int_E W_{\phi_{\mu,\delta}}(ywu)
\overline{\psi_I(u)}\,du
=
\int_U\phi_{\mu,\delta}(x)
\int_E I^W_{\mu,\delta}(ywux)
\overline{\psi_I(u)}\,du\,dx.
\]
For $u\in\overline{U}_w$ and $x\in U$, write
$ux=hv$, where $h\in U_w$ and
$v=P_x(u)\in\overline{U}_w$.
By \eqref{compatibility}, we have
\[
I^W_{\mu,\delta}(ywux)\overline{\psi_I(u)}
=
\psi_I(x)I^W_{\mu,\delta}(ywv)
\overline{\psi_I(v)}.
\]
By Lemma~\ref{lem:Px}, for $i<j$ we have
\[
(P_x(u))_{ij}
=x_{ii}^{-1}\Bigl(
x_{ij}+\sum_{i<\ell<j}u_{i\ell}x_{\ell j}
+u_{ij}x_{jj}
\Bigr),
\]
where $m_{ij}$ denotes the (i,j)-th block of $m$. Observe that for each fixed $i,j$, only the blocks
$u_{i\ell}$ with $\ell\leq j$ appear in the formula. Thus the Jacobian
matrix of $P_x$ is block triangular, with diagonal
blocks representing the linear transformations
$Z\mapsto x_{ii}^{-1}Z x_{jj}$. Since $x_{ii}$ and
$x_{jj}$ are unipotent, these linear transformations have determinant $1$. Therefore, the Jacobian of $P_x$ equals $1$, and consequently $dv=du$. Since the inverse of $P_x$ is $P_{x^{-1}}$ by \eqref{eq:Pxinverse}, Lemma~\ref{lem:JmuExbound} together with \eqref{eq:Fmu} gives
\begin{equation}\label{eq:Whitint-Jmu}
\int_E W_{\phi_{\mu,\delta}}(ywu)
\overline{\psi_I(u)}\,du
=
\int_U\psi_I(x)\phi_{\mu,\delta}(x)
J_\mu(E,x)\,dx.
\end{equation}
So far, we have assumed $\mu\in \mathcal C_a$. By the holomorphic continuation of $W_{\phi_{\mu,\delta}}$ described below \eqref{eq:Jacquet-pairing}, the left hand side is holomorphic in $\mu\in\mathcal T_a$. Also, by Lemma~\ref{lem:JmuExbound} and Lemma~\ref{lem:integrable-vector}, the right hand side is holomorphic in $\mu\in\mathcal T_a$ as well. Thus \eqref{eq:Whitint-Jmu}
extends to $\mathcal T_a$. \par 
Fix an orthant $\mathcal O_{\boldsymbol\varepsilon}$.
By Lemma~\ref{lem:JmuExlimit}, the bound
\eqref{eq:JmuExbound}, and dominated convergence
applied to \eqref{eq:Whitint-Jmu}, we obtain
\[
\lim_{\substack{r_\alpha\to0^+,\;T_\alpha\to\infty\\
                \alpha\in A_w}}
\int_{B_{\boldsymbol\varepsilon}(\boldsymbol r,\boldsymbol T )}
W_{\phi_{\mu,\delta}}(ywu)
\overline{\psi_I(u)}\,du
=
\int_U\psi_I(x)\phi_{\mu,\delta}(x)
J_\mu(\mathcal O_{\boldsymbol\varepsilon},x)\,dx.
\]
Summing over the orthants and applying the second statement of
Lemma~\ref{lem:JmuExlimit}, we obtain
\[
\int_{\overU_w} W_{\phi_{\mu,\delta}}(ywu)
\overline{\psi_I(u)}\,du
=
\mathcal I_w(y,\mu,\delta)
\int_U\psi_I(x)\phi_{\mu,\delta}(x)\,dx.
\]
The integral in the right hand side is holomorphic on
$\mathcal T_a$ and equals
$W_{\phi_{\mu,\delta}}(1)$, by \eqref{eq:Jacquet-pairing}. This finishes the proof.
\end{proof}

We shall now prove the Direct Integral Representation Conjecture. While Buttcane uses principal series representations induced from the characters of the upper triangular Borel subgroups and defines matrix-valued Whittaker functions associated to a $K$-type $\sigma$, our principal series representations use the lower triangular Borel subgroup, and we use scalar-valued Whittaker functions associated to $K$-finite functions. We first reconcile the two formulations. \par
Recall \eqref{eq:KM}. 
Back to our formulation \eqref{eq:phiqextension} using characters on $B_{-}$, define
\begin{equation}\label{eq:phitilde}
\widetilde\phi_{\mu,\delta}(g)
=\phi_{\mu,\delta}(g^{-1}w_l).
\end{equation}
For $b\in B$, we have
\[
\widetilde\phi_{\mu,\delta}(bg)
=I_{\mu^{w_l},\delta^{w_l}}\bigl(\operatorname{diag}(b_{11},\ldots,b_{nn})\bigr) \widetilde\phi_{\mu,\delta}(g).
\]
Thus $\widetilde\phi_{\mu,\delta}$ belongs to the
principal series representation using $B$, with reversed parameters
$\mu^{w_l}=(\mu_n,\ldots,\mu_1)$ and $\delta^{w_l}=(\delta_n,\ldots,\delta_1)$ in Buttcane's convention.
Moreover, we have
\begin{equation}\label{eq:Jacquetphitilde}
W_{\phi_{\mu,\delta}}(g)
=\int_{U} \widetilde\phi_{\mu,\delta}(w_lxg)
\overline{\psi_I(x)}\,dx.
\end{equation}
By the Peter--Weyl theorem, there exist finitely many
irreducible representations $\sigma_j$ of $K$,
vectors $v_j\in V_{\sigma_j}$, and linear functionals
$\ell_j\in V_{\sigma_j}^*$ such that
\[
\widetilde\phi_{\mu,\delta}(g)
=\sum_j \ell_j\bigl(
I_{\mu^{w_l},\delta^{w_l},\sigma_j}(g)v_j
\bigr).
\]
Here $\sigma_j$, $v_j$, and $\ell_j$ can be chosen
independently of $\mu$, because
$\widetilde\phi_{\mu,\delta}$ restricted to $K$ is the function $q(k^{-1}w_l)$, which is independent of $\mu$. By the linearity of the Jacquet integral, it follows that
\begin{equation}\label{eq:Wphipeterweyl}
W_{\phi_{\mu,\delta}}(g)
=\sum_j \ell_j\bigl(
W_{\sigma_j}(g,\mu^{w_l},\delta^{w_l})v_j
\bigr).
\end{equation}
Choose $q$ as in Lemma~\ref{lem:integrable-vector},
so that $W_{\phi_{\mu,\delta}}(1)\ne 0$. By Theorem~\ref{thm:BesselkernelIw},
the integral
\begin{equation}\label{eq:linWhitint}
\int_{\overline U_w}
\sum_j \ell_j\bigl(
W_{\sigma_j}(ywu,\mu^{w_l},\delta^{w_l})v_j
\bigr)\overline{\psi_I(u)}\,du
\end{equation}
converges in the sense of Definition~\ref{def:rectangular-conv},
and equals
\[
\mathcal I_w(y,\mu,\delta)
\sum_j \ell_j\bigl(
W_{\sigma_j}(1,\mu^{w_l},\delta^{w_l})v_j
\bigr).
\]
On the other hand, whenever $K_w$ is defined through \eqref{eq:Kwtildedef} and \eqref{eq:Kwdef}, the integral \eqref{eq:linWhitint} equals
\[
K_w(y,\mu^{w_l},\delta^{w_l})
\sum_j \ell_j\bigl(
W_{\sigma_j}(1,\mu^{w_l},\delta^{w_l})v_j
\bigr).
\]
From this, we obtain
\begin{equation}\label{eq:DIRC-reversed}
K_w(y,\mu^{w_l},\delta^{w_l})
=\mathcal I_w(y,\mu,\delta).
\end{equation}
Consequently, to prove the Direct Integral
Representations Conjecture, which claims
\[
K_w(y,\mu,\delta)=\mathcal I_w(y,\mu,\delta),
\]
it suffices to reverse the parameter and prove that
\[
\mathcal I_w(y,\mu,\delta)
=\mathcal I_w(y,\mu^{w_l},\delta^{w_l}).
\]
We establish this in the following lemma.
\begin{lem}\label{lem:mu-reversal}
For every tempered $\mu$ and every parity $\delta$, we have
\[
\mathcal I_w(y,\mu,\delta)
=\mathcal I_w(y,\mu^{w_l},\delta^{w_l}).
\]
\end{lem}
\begin{proof}
Fix a tempered parameter $\mu_0$ and choose $q$ as in
Lemma~\ref{lem:integrable-vector}, so that
$W_{\phi_{\mu_0,\delta}}(1)\ne 0$. First, we shall prove that if $\nu\in\mathcal C_a$ then 
\eqref{eq:DIRCidentity} holds for an arbitrary smooth
$K$-finite function $p$ of parity $\gamma$. Let
$\phi_{\nu,\gamma}$ be defined by
\eqref{eq:phiqextension} with $p$ in place of $q$.
Recall that the argument up to
\eqref{eq:Whitint-Jmu} holds for $\nu\in \mathcal C_a$. Then \eqref{eq:JmuExbound},
Lemma~\ref{lem:JmuExlimit}, and dominated convergence
yields the desired identity
\begin{equation}\label{eq:chamber-rectangular-identity}
\int_{\overU_w}
W_{\phi_{\nu,\gamma}}(ywu)
\overline{\psi_I(u)}\,du
=
\mathcal I_w(y,\nu,\gamma)
W_{\phi_{\nu,\gamma}}(1).
\end{equation}
Thus the special choice of $q$ in
Lemma~\ref{lem:integrable-vector} is needed to
establish the identity throughout $\mathcal T_a$, but it is not necessary for the smaller region $\mathcal C_a$. \par
For $t>0$, write $\mu_t=\mu_0+t\rho$, with $\rho$ given by \eqref{eq:halfsum}. We have
$\mu_t\in\mathcal T_a$ and
$\mu_t^{w_l}\in\mathcal C_a$ for sufficiently small $t>0$. The Whittaker functions satisfy functional equations, and using Buttcane's notion of matrix-valued Whittaker functions $W_\sigma$, it can be written in \cite[(18)]{buttcane2024bessel} as
\begin{equation}\label{eq:Wsigmafuncteq}
W_\sigma(g,\nu,\gamma)
=
M_\sigma(w,\nu,\gamma)
W_\sigma(g,\nu^w,\gamma^w),
\end{equation}
where $M_\sigma(w,\nu,\gamma)\in
\operatorname{End}(V_\sigma)$ is independent of $g$. As in \eqref{eq:Wphipeterweyl}, write
\[
W_{\phi_{\mu_t,\delta}}(g)
=
\sum_j \ell_j\bigl(
W_{\sigma_j}(g,\mu_t^{w_l},\delta^{w_l})v_j
\bigr).
\]
Applying \eqref{eq:Wsigmafuncteq} with
$w=w_l$, we obtain
\begin{equation}\label{eq:Wmutfuncteq}
W_{\phi_{\mu_t,\delta}}(g)
=
\sum_j \ell_{j,t}\bigl(
W_{\sigma_j}(g,\mu_t,\delta)v_j
\bigr),
\end{equation}
where
\[
\ell_{j,t}
=
\ell_j\circ
M_{\sigma_j}(w_l,\mu_t^{w_l},\delta^{w_l})
\in V_{\sigma_j}^*.
\]
Define a function $q_t':K\to\mathbb C$ by
\[
q_t'(k)
=\sum_j\ell_{j,t}\bigl(
\Sigma_{\delta,\sigma_j}
\sigma_j(w_l k^{-1})v_j
\bigr).
\]
Then $q'_t$ is smooth and $K$-finite. Also, since $\Sigma_{\delta,\sigma}\sigma(m)
=\chi_\delta(m)\Sigma_{\delta,\sigma}$, we have
\[
q_t'(km)=\chi_{\delta^{w_l}}(m)q_t'(k)
\]
for $m\in M$. Thus $q'_t$ satisfies the property of $q$ for the parameter $\delta^{w_l}$. Let $\phi'_{\mu_t^{w_l},\delta^{w_l}}$ be defined
by \eqref{eq:phiqextension} with $q_t'$ in place
of $q$, and let $\widetilde{\phi}'_{\mu_t^{w_l},\delta^{w_l}}$ be as defined by \eqref{eq:phitilde}. By the definition of $q_t'$, we have
\[
\widetilde{\phi}'_{\mu_t^{w_l},\delta^{w_l}}(uak)
=I_{\mu_t,\delta}(a)
\sum_j\ell_{j,t}\bigl(
\Sigma_{\delta,\sigma_j}\sigma_j(k)v_j
\bigr)
=\sum_j\ell_{j,t}\bigl(
I_{\mu_t,\delta,\sigma_j}(uak)v_j
\bigr).
\]
for $u\in U$, $a\in Y^+$, and $k\in K$. Applying the Jacquet integral \eqref{eq:Jacquetphitilde} to both sides
and using \eqref{eq:Wsigma} and \eqref{eq:Wmutfuncteq},
we obtain
\[
W_{\phi_{\mu_t,\delta}}(g)
=
W_{\phi'_{\mu_t^{w_l},\delta^{w_l}}}(g).
\]
Applying Theorem~\ref{thm:BesselkernelIw} to the
left hand side and
\eqref{eq:chamber-rectangular-identity}
to the right hand side gives
\[
\begin{aligned}
&\mathcal I_w(y,\mu_t,\delta)
W_{\phi_{\mu_t,\delta}}(1)=
\mathcal I_w(y,\mu_t^{w_l},\delta^{w_l})
W_{\phi_{\mu_t,\delta}}(1).
\end{aligned}
\]
Letting $t\to0^+$ and using the holomorphy of
$\mathcal I_w(y,\mu,\delta)$ and $W_{\phi_{\mu,\delta}}(1)$
on $\mu\in \mathcal T_a$, we obtain
\[
\bigl(
\mathcal I_w(y,\mu_0,\delta)
-
\mathcal I_w(y,\mu_0^{w_l},\delta^{w_l})
\bigr)
W_{\phi_{\mu_0,\delta}}(1)=0.
\]
Since $W_{\phi_{\mu_0,\delta}}(1)\ne0$,
the lemma follows.
\end{proof}

\begin{thm}\label{thm:DIRC}
Let $\mu\in \C^n$ be tempered and let $\delta\in (\Z/2\Z)^n$. Whenever the Bessel kernel $K_w$ admits the Whittaker integral representation \eqref{eq:Kwtildedef}--\eqref{eq:Kwdef2}, we have
\[
K_w(y,\mu,\delta)=\mathcal I_w(y,\mu,\delta).
\]
Consequently, if $K_w$ admits this representation for tempered parameters, it extends holomorphically to $\mathcal T_a$.
\end{thm}

\begin{proof}
Recall that we have \eqref{eq:DIRC-reversed} as a direct consequence of Theorem~\ref{thm:BesselkernelIw}. Therefore, the proof follows immediately from Lemma~\ref{lem:mu-reversal}.
\end{proof}

\section{Mellin--Barnes representation of Bessel kernels}
\label{sec:MBIC}
Fix a relevant Weyl element $w=w(a_1,\ldots,a_k)$. In this section, we derive a Mellin--Barnes representation for $\mathcal I_w(y,\mu,\delta)$. 
\subsection{Formal derivation of the Mellin--Barnes representation}
\label{sec:formalMB}
In this section, we derive the Mellin--Barnes representation via a formal computation. The computation is justified in Section~\ref{sec:MB-improper}. For $z=(z_q)_{q\in Q_w}$ and
$\boldsymbol \ell=(\ell_q)_{q\in Q_w}\in\{0,1\}^{Q_w}$, define
\begin{equation}\label{eq:L-kappa}
 L_\alpha(z)
 =(Ez)_\alpha-\nu_\alpha
 =\sum_{q\in Q_w}e_{q,\alpha}z_q-\nu_\alpha,
 \quad
 \kappa_\alpha(\boldsymbol \ell)
 \equiv
 \eta_\alpha+\sum_{q\in Q_w}e_{q,\alpha}\ell_q
 \pmod2.
\end{equation}
Assume that $\mu$ is tempered. Then by \eqref{nueta}, each $\nu_\alpha$ is purely imaginary. For the formal derivation, we temporarily assume that $\sigma=(\sigma_q)_{q\in Q_w}$ satisfy 
\begin{equation}\label{positive-Mellin-lines}
 0<\sigma_q<1,\quad
 0<\operatorname{Re}L_\alpha(\sigma)
 =(E\sigma)_\alpha<1
\end{equation}
for all $q\in Q_w$ and $\alpha\in A_w$, and take the vertical contours $\Re z_q=\sigma_q$. The specific value of $\sigma$ is given later in Section~\ref{sec:MB-improper}. \par
Recall \eqref{eq:mq}. We
formally apply Mellin inversion \eqref{eq:exinversion} to every nonreciprocal phase
term in \eqref{IwRymudelta}. Then each term gives
\[
\begin{aligned}
e(\gamma_q(y)\mathfrak m_q)
&=\frac12\sum_{\ell_q=0}^1
\int_{\Re z_q=\sigma_q}
G_{\ell_q}(z_q)
\chi_{-z_q}^{\ell_q}(\gamma_q(y))
\prod_{\alpha\in A_w}
\chi_{-e_{q,\alpha}z_q}^{e_{q,\alpha}\ell_q}(x_\alpha)
\frac{dz_q}{2\pi i}.
\end{aligned}
\]
Combining the resulting
factors with the original powers of $x_\alpha$, we obtain
\[
\begin{aligned}
&\chi_{\nu_\alpha-1}^{\eta_\alpha}(x_\alpha)
\prod_{q\in Q_w}
\chi_{-e_{q,\alpha}z_q}^{e_{q,\alpha}\ell_q}(x_\alpha)=
\chi_{-L_\alpha(z)-1}^{\kappa_\alpha(\boldsymbol\ell)}(x_\alpha).
\end{aligned}
\]
A simple change of variables $x\mapsto 1/x$ in \eqref{eq:Gell} gives
\begin{equation}\label{eq:reciprocal-Mellin-evaluation}
\begin{aligned}
 \int_{\R^\times}
 e(x^{-1})\chi_{-L-1}^\kappa(x)\,dx=G_\kappa(L),
\end{aligned}
\end{equation}
for $0<\Re L<1$. Applying this to the reciprocal phase terms in \eqref{IwRymudelta} and using \eqref{Iw-factorization}, we obtain
\begin{equation}\label{eq:formal-endpoint-MB}
 \mathcal I_w(y,\mu,\delta)
=
 \frac{C_w(y,\mu,\delta)}{2^{|Q_w|}}
 \sum_{\boldsymbol \ell\in\{0,1\}^{|Q_w|}}
 \int_{\operatorname{Re}z=\sigma}
 F_{\boldsymbol \ell}(z,y,\mu,\delta)
 \prod_{q\in Q_w}\frac{dz_q}{2\pi i},
\end{equation}
where
\begin{equation}\label{eq:F-endpoint}
\begin{aligned}
 F_{\boldsymbol \ell}(z,y,\mu,\delta)
 &=
 \prod_{q\in Q_w}
 G_{\ell_q}(z_q)
 \chi_{-z_q}^{\ell_q}(\gamma_q(y))
 \prod_{\alpha\in A_w}
 G_{\kappa_\alpha(\boldsymbol \ell)}(L_\alpha(z)).
\end{aligned}
\end{equation}
This is the desired formula for the Mellin--Barnes representation of $\mathcal I_w(y,\mu,\delta)$. 

\subsection{Convergence of the Mellin--Barnes integral}
\label{sec:MB-improper}
We end this paper with a justification of the formally derived formula \eqref{eq:formal-endpoint-MB}. The key idea is to obtain the integrand
\eqref{eq:F-endpoint} as a signed Mellin transform
and then recover $\mathcal I_w^{(R)}$ by Mellin inversion. To obtain the $|Q_w|$-dimensional Mellin transform, we replace the coefficients $\gamma_q(y)$, $q\in Q_w$, in \eqref{IwRymudelta} with independent variables $c_q$. The original integral is then recovered by letting
$c_q=\gamma_q(y)$ after Mellin inversion. \par
Assume that $\mu$ is tempered. Write $d=|A_w|$, $N=|Q_w|$, and $M=d+N$. By Lemma~\ref{lem:direct-index-verification}, each
$q\in Q_{w,j}$ corresponds to a unique set of disjoint
paths $\mathbf p\in\mathcal P_j$. Let $\tau=(\tau_q)_{q\in Q_w}$ satisfy $\tau_q=\tau_{j,\mathbf p}>0$, where $\tau_{j,\mathbf p}$ are given by Lemma~\ref{lem:positive-weights}. Under this correspondence, the exponent vector
$q_{j,\mathbf p}$ defined in \eqref{eq:qjp} is
the column of $E$ indexed by $q\in Q_w$. Thus
\[
(E\tau)_\alpha
 =\sum_{q\in Q_w}E_{\alpha, q}\tau_q>0
\]
for every $\alpha\in A_w$. We let $D_\alpha$ denote the positive quantity $(E\tau)_\alpha$. Let $\epsilon>0$ be sufficiently small, so that
\[
 \epsilon\Bigl(
 \sum_{q\in Q_w}\tau_q+
 \sum_{\alpha\in A_w}D_\alpha
 \Bigr)<\frac1{2M},
\]
and let
\begin{equation}\label{eq:lines}
 \sigma_q=\epsilon\tau_q,\quad
 \rho_\alpha=(E\sigma)_\alpha=\epsilon D_\alpha, \quad S=\sum_q\sigma_q+\sum_\alpha\rho_\alpha.
\end{equation}
Then $0<\sigma_q,\rho_\alpha<1$ and $S<\frac{1}{2M}$. In particular, since $\mu$ is tempered, we have $\Re L_\alpha(z)=\rho_\alpha$ for $z=(z_q)_{q\in Q_w}$ with $\Re z_q=\sigma_q$.
Thus our choice of parameters satisfy \eqref{positive-Mellin-lines}. \par
For $\boldsymbol c=(c_q)_{q\in Q_w}\in(\R^\times)^N$ and $x=(x_\alpha)_{\alpha\in A_w}\in (\R^\times)^d$, write
\[
\Phi_{\boldsymbol c}(x)=\sum_\alpha x_\alpha^{-1}
+\sum_q c_q\mathfrak m_q(x),
\]
and define
\begin{equation}\label{eq:family} J(\boldsymbol c)=\int_{(\R^\times)^d}
 e\bigl(\Phi_{\boldsymbol c}(x)\bigr)
 \prod_\alpha
 \chi_{\nu_\alpha-1}^{\eta_\alpha}(x_\alpha)\,dx_\alpha.
\end{equation}
Integrals of this form appear in the theory of generalized
hypergeometric functions (see \cite[Section~2]{gelfand2004hyper}). Since replacing $\gamma_q(y)$ with nonzero
coefficients $c_q$ does not change the set
$\Lambda_w$ of exponent vectors of the phase,
the argument in Section~\ref{sec:IwRconv}
shows that $J(\boldsymbol c)$ converges in the
sense of Definition~\ref{def:rectangular-conv}. By \eqref{IwRymudelta}, letting $c_q=\gamma_q(y)$
gives $\mathcal I_w^{(R)}(y,\mu,\delta)=J(\boldsymbol c)$. \par
We now compute the signed Mellin transform of $J(\boldsymbol c)$
and justify Mellin inversion as an improper integral. For this, we need to establish some bounds on $J(\boldsymbol c)$. The Mellin transform requires
a decay estimate for $J(\boldsymbol c)$, while Mellin inversion requires
additional regularity in the form of H\"{o}lder continuity.
For a compact set $D\subset(\R^\times)^d$, let
\begin{equation}\label{eq:JDc}
J_D(\boldsymbol c)
=\int_D e(\Phi_{\boldsymbol c}(x))
\prod_{\alpha\in A_w}
\chi_{\nu_\alpha-1}^{\eta_\alpha}(x_\alpha)
\,dx.
\end{equation}

\begin{lem}\label{lem:ferbound}
For $\boldsymbol\varepsilon=(\varepsilon_q)_{q\in Q_w}\in\{\pm1\}^N$ and $r=(r_q)_{q\in Q_w}\in\R^N$,
let
\[
 f_{\boldsymbol\varepsilon}(r)
 =e^{\sigma\cdot r}
 J((\varepsilon_qe^{r_q})_{q\in Q_w}).
\]
Then there exist constants $C,\eta,\beta>0$ such that
\begin{equation}\label{eq:holder}
 |f_{\boldsymbol\varepsilon}(r)|
 \leq Ce^{-\eta\|r\|},\quad
 |f_{\boldsymbol\varepsilon}(r+ h )-f_{\boldsymbol\varepsilon}(r)|
 \leq C\| h \|^\beta e^{-\eta\|r\|},
\end{equation}
whenever $ h \in \R^N$ satisfies $\|  h \|\leq 1$.
\end{lem}

\begin{proof}
Fix the sign $\boldsymbol\varepsilon\in\{\pm1\}^N$ and write
$c_q=\varepsilon_qe^{r_q}$.
For each $\boldsymbol\omega\in\{\pm1\}^d$,
we consider the orthant $\mathcal O_{\boldsymbol\omega}$
and write $x_\alpha=\omega_\alpha e^{v_\alpha}$,
where $v_\alpha=\log|x_\alpha|$. Let
\[
\Phi_{\boldsymbol\omega,\boldsymbol\varepsilon}
 ( v,r)
 =\sum_{\alpha\in A_w}\omega_\alpha e^{-v_\alpha}
 +\sum_{q\in Q_w}\varepsilon_q
 \Bigl(\prod_{\alpha\in A_w}
 \omega_\alpha^{E_{\alpha,q}}\Bigr)
 e^{E_q\cdot v+r_q}.
\]
Note that we have
$\Phi_{\boldsymbol c}(x)
=\Phi_{\boldsymbol\omega,\boldsymbol\varepsilon}( v,r)$
under this substitution.
Let $\phi\in C_c^\infty(\R^d)$ be a
nonnegative function satisfying
\eqref{eq:lattice-partition}.
For $ m\in\Z^d$ and a rectangle
$U\subset\R^d$, define
\begin{equation}\label{eq:Jmdr}
\widetilde{J}_{\boldsymbol \omega,  m,U}(r)
=\int_U\phi( v- m)
e\bigl(\Phi_{\boldsymbol\omega,\boldsymbol\varepsilon}
( v,r)\bigr)
\prod_{\alpha\in A_w}
\omega_\alpha^{\eta_\alpha}
e^{\nu_\alpha v_\alpha}\,d v.
\end{equation}
The integrand equals that of $J(\boldsymbol c)$
on the orthant $\mathcal O_{\boldsymbol\omega}$
after applying the logarithmic change of
variables, with the additional cutoff
$\phi( v- m)$. \par

Write
\[
 s_\alpha=-m_\alpha,\quad
 s_q=E_q\cdot m+r_q,\quad
 H=\max\{0,\max_\alpha s_\alpha,\max_qs_q\}.
\]
Since $\mu$ is tempered, $\Re\nu=0$. Also, since the restriction of $\mathbf1_U$ to any line
parallel to $\xi$ is the characteristic function of
an interval, we have
$\mathcal V_{\xi,m,K}(\mathbf1_U)\le3$,
uniformly in $U$ and $m$. Therefore, by Lemma~\ref{lem:localized-decay}, we have
\begin{equation}\label{eq:cell}
 |\widetilde J_{\boldsymbol\omega, m,U}
 (r)|\ll e^{-H/M},
\end{equation}
uniformly in $\boldsymbol\omega$, $ m$,
$r$, and $U$. 

Recall \eqref{eq:lines}. Since $\rho=E\sigma$, we have
\[
\sigma\cdot r
=\sum_{\alpha\in A_w}\rho_\alpha s_\alpha
+\sum_{q\in Q_w}\sigma_qs_q,
\]
hence
\[
\begin{aligned}
\frac{H}{2M}-\sigma\cdot r
&=\Bigl(\frac1{2M}-S\Bigr)H +\sum_{\alpha\in A_w}\rho_\alpha(H-s_\alpha)
+\sum_{q\in Q_w}\sigma_q(H-s_q).
\end{aligned}
\]
By definition, $H\geq0$ and
$H\geq s_\alpha,s_q$.
Also, for any $s=s_\alpha$ or $s_q$,
we have $|s|\leq H+(H-s)$.
Since $S<1/(2M)$ and all $\rho_\alpha$
and $\sigma_q$ are positive, we deduce that
\[
\frac{H}{2M}-\sigma\cdot r
\gg \sum_{\alpha\in A_w}|s_\alpha|
+\sum_{q\in Q_w}|s_q| \gg \| m\|+\|r\|.
\]
Consequently, for some $\eta>0$,
\begin{equation}\label{eq:gap}
 \sigma\cdot r-\frac{H}{2M}
 \leq-\eta(\| m\|+\|r\|).
\end{equation}
Combining \eqref{eq:cell} and \eqref{eq:gap} gives
\[
 e^{\sigma\cdot r}
 |\widetilde J_{\boldsymbol\omega, m,U}
 (r)|
 \ll e^{-\eta(\| m\|+\|r\|)}.
\]
For a compact subset
$D\subset(\R^\times)^d$ such that
$D\cap\mathcal O_{\boldsymbol\omega}$ is a rectangle
for every $\boldsymbol\omega\in\{\pm1\}^d$, let
\[
U_{\boldsymbol\omega,D}
=\{ v\in\R^d:
(\omega_\alpha e^{v_\alpha})_{\alpha\in A_w}
\in D\}.
\]
For each $\boldsymbol\omega$, $U_{\boldsymbol\omega,D}$
is either empty or a rectangle. By
\eqref{eq:lattice-partition}, we have
\[
J_D((\varepsilon_qe^{r_q})_q)
=\sum_{\boldsymbol\omega\in\{\pm1\}^d}
\sum_{ m\in\Z^d}
\widetilde{J}_{\boldsymbol\omega, m,
U_{\boldsymbol\omega,D}}(r).
\]
We deduce that
\begin{equation}\label{eq:uniform-physical-truncation}
 e^{\sigma\cdot r}
 |J_D((\varepsilon_qe^{r_q})_q)|
 \ll e^{-\eta\|r\|},
\end{equation}
uniformly in $D$. As $D$ tends to $(\R^\times)^d$, the characteristic functions $\mathbf1_{U_{\boldsymbol\omega,D}}$ converge to $1$
almost everywhere on $\R^d$. Since $\mathcal V_{\xi,m,K}(\mathbf1_{U_{\boldsymbol\omega,D}})\le3$, Lemma~\ref{lem:global-oscillatory-convergence}(iii) gives $J_D(\boldsymbol c)\to J(\boldsymbol c)$. This proves the first estimate in \eqref{eq:holder}.

For the H\"older estimate, let $\| h \|\le1$.
On the support of $\phi( v- m)$,
we have
\[
\begin{aligned}
&\Phi_{\boldsymbol\omega,\boldsymbol\varepsilon}( v,r+ h )
-\Phi_{\boldsymbol\omega,\boldsymbol\varepsilon}( v,r)
=\sum_{q\in Q_w}\varepsilon_q
\Bigl(\prod_{\alpha\in A_w}
\omega_\alpha^{E_{\alpha,q}}\Bigr)
e^{E_q\cdot v+r_q}
(e^{h_q}-1)
\ll \| h \|e^H.
\end{aligned}
\]
Since $|e(a)-e(b)|\ll|a-b|$ for $a,b\in \R$, we obtain
\[
|\widetilde{J}_{\boldsymbol \omega,  m,U}(r+ h )-\widetilde{J}_{\boldsymbol \omega,  m,U}(r)|
\ll \| h \|e^H.
\]
On the other hand, the definition of $H$ gives
\[
\bigl|\max\{0,\max_\alpha s_\alpha,
\max_q(s_q+h_q)\}-H \bigr|
\leq\| h \|\le1.
\]
Thus, applying \eqref{eq:cell} at both
$r$ and $r+ h $, we obtain
\[
|\widetilde{J}_{\boldsymbol \omega,  m,U}(r+ h )-\widetilde{J}_{\boldsymbol \omega,  m,U}(r)|
\ll e^{-H/M}.
\]
Combining the two bounds yields
\[
|\widetilde{J}_{\boldsymbol \omega,  m,U}(r+ h )-\widetilde{J}_{\boldsymbol \omega,  m,U}(r)|
\ll \min\{
\| h \|e^H,
e^{-H/M}
\}.
\]
Using the elementary bound
$\min\{A,B\}\leq A^\beta B^{1-\beta}$ with $\beta=\frac1{2(M+1)}$, we obtain
\[
|\widetilde{J}_{\boldsymbol \omega,  m,U}(r+ h )-\widetilde{J}_{\boldsymbol \omega,  m,U}(r)|
\ll\| h \|^\beta
e^{-H/(2M)}.
\]
To incorporate the factor $e^{\sigma\cdot r}$ in the definition of $f_{\boldsymbol \varepsilon}(r)$, write
\[
\begin{aligned}
&e^{\sigma\cdot h }\widetilde{J}_{\boldsymbol \omega,  m,U}(r+ h )
-\widetilde{J}_{\boldsymbol \omega,  m,U}(r)=
e^{\sigma\cdot h }
\bigl(\widetilde{J}_{\boldsymbol \omega,  m,U}(r+ h )-\widetilde{J}_{\boldsymbol \omega,  m,U}(r)\bigr)
+(e^{\sigma\cdot h }-1)\widetilde{J}_{\boldsymbol \omega,  m,U}(r).
\end{aligned}
\]
Since $|e^{\sigma\cdot h }-1|\ll\| h \|$
and $\| h \|\le1$, the preceding bound,
together with \eqref{eq:cell}, gives
\[
|e^{\sigma\cdot h }\widetilde{J}_{\boldsymbol \omega,  m,U}(r+ h )
-\widetilde{J}_{\boldsymbol \omega,  m,U}(r)|
\ll\| h \|^\beta e^{-H/(2M)}.
\]
Multiplying by $e^{\sigma\cdot r}$
and applying \eqref{eq:gap}, we obtain
\[
\left|
e^{\sigma\cdot(r+ h )}\widetilde{J}_{\boldsymbol \omega,  m,U}(r+ h )
-e^{\sigma\cdot r}\widetilde{J}_{\boldsymbol \omega,  m,U}(r)
\right|
\ll\| h \|^\beta
e^{-\eta(\| m\|+\|r\|)}.
\]
Summing over $ m\in\Z^d$ and the finitely
many orthants $\mathcal O_{\boldsymbol\omega}$, as in the proof of the first
estimate, and then letting $D$ tend to $(\R^\times)^d$ gives
\[
|f_{\boldsymbol\varepsilon}(r+ h )
-f_{\boldsymbol\varepsilon}(r)|
\ll\| h \|^\beta e^{-\eta\|r\|}.
\]
This proves the second estimate in \eqref{eq:holder}.
\end{proof}

\begin{lem}\label{lem:Jcmellin}
For $\Re z=\sigma$ and
$\boldsymbol\ell\in \{0,1\}^{N}$, the signed Mellin transform
of $J(\boldsymbol c)$ is absolutely convergent and satisfies
\begin{equation}\label{eq:mellin}
\begin{aligned}
 \int_{(\R^\times)^N}J(\boldsymbol c)
 \prod_{q\in Q_w}\chi_{z_q-1}^{\ell_q}(c_q)
 \prod_{q\in Q_w}dc_q
 &=\prod_{q\in Q_w}G_{\ell_q}(z_q)
 \prod_{\alpha\in A_w}
 G_{\kappa_\alpha(\boldsymbol\ell)}(L_\alpha(z)).
\end{aligned}
\end{equation}
\end{lem}

\begin{proof}
The decay estimate \eqref{eq:holder} gives
\[
\begin{aligned}
&\int_{(\R^\times)^N}|J(\boldsymbol c)|
\prod_{q\in Q_w}|c_q|^{\sigma_q-1}\,d\boldsymbol c=
\sum_{\boldsymbol\varepsilon\in\{\pm1\}^N}
\int_{\R^N}|f_{\boldsymbol\varepsilon}(r)|\,dr
<\infty.
\end{aligned}
\]
Thus the signed Mellin transform of $J(\boldsymbol c)$ converges
absolutely on $\Re z=\sigma$. By
\eqref{eq:uniform-physical-truncation}, the same
holds for $J_D(\boldsymbol c)$, uniformly for any rectangle $D$. \par 
For positive vectors $\boldsymbol a<\boldsymbol A$ in $\R^N$ and
$\boldsymbol b<\boldsymbol B$ in $\R^d$, indexed by $Q_w$ and $A_w$
respectively, let
\[
\begin{aligned}
C(\boldsymbol a,\boldsymbol A)
&=\{u\in(\R^\times)^N:
a_q\leq |u_q|\leq A_q
\text{ for all }q\in Q_w\},\\
D(\boldsymbol b,\boldsymbol B)
&=\{ v\in(\R^\times)^d:
b_\alpha\leq |v_\alpha|\leq B_\alpha
\text{ for all }\alpha\in A_w\}.
\end{aligned}
\]
Since both domains are finite unions of
compact rectangles, Fubini's theorem gives
\[
\begin{aligned}
&\int_{C(\boldsymbol a,\boldsymbol A)}J_{D(\boldsymbol b,\boldsymbol B)}(\boldsymbol c)
\prod_{q\in Q_w}
\chi_{z_q-1}^{\ell_q}(c_q)\,d\boldsymbol c \\  
&\quad =\int_{D(\boldsymbol b,\boldsymbol B)}
\prod_{\alpha\in A_w}
e(x_\alpha^{-1})
\chi_{\nu_\alpha-1}^{\eta_\alpha}(x_\alpha)
\prod_{q\in Q_w}
\Bigl(
\int_{a_q\leq |c_q|\leq A_q}
e(c_q\mathfrak m_q(x))
\chi_{z_q-1}^{\ell_q}(c_q)\,dc_q
\Bigr)dx.
\end{aligned}
\]
We first let $a_q\to0^+$ and $A_q\to\infty$
for every $q\in Q_w$, keeping $D(\boldsymbol b,\boldsymbol B)$ fixed.
Since each $|\mathfrak m_q(x)|$ is bounded above and away
from zero on $D(\boldsymbol b,\boldsymbol B)$, it follows from \eqref{eq:Gell} that
the inner integrals converge uniformly in $x\in D(\boldsymbol b,\boldsymbol B)$ to
\[
G_{\ell_q}(z_q)
\chi_{-z_q}^{\ell_q}(\mathfrak m_q(x)).
\]
We may therefore pass the limits through
the integral over $D(\boldsymbol b,\boldsymbol B)$. This gives
\begin{equation}\label{eq:JClimit}
\begin{aligned}
\int_{(\R^\times)^N}J_{D(\boldsymbol b,\boldsymbol B)}(\boldsymbol c)
\prod_{q\in Q_w}
\chi_{z_q-1}^{\ell_q}(c_q)\,d\boldsymbol c&=\prod_{q\in Q_w}G_{\ell_q}(z_q)
\int_{D(\boldsymbol b,\boldsymbol B)}
\prod_{\alpha\in A_w}
e(x_\alpha^{-1})
\chi_{-L_\alpha(z)-1}^{
\kappa_\alpha(\boldsymbol\ell)}(x_\alpha)\,dx,
\end{aligned}
\end{equation}
using the definitions \eqref{eq:L-kappa}. \par 
Finally, we let $b_\alpha\to0^+$ and
$B_\alpha\to\infty$ for every $\alpha\in A_w$. On the left hand side of \eqref{eq:JClimit}, the uniform estimate \eqref{eq:uniform-physical-truncation} justifies the interchange of limit and the integral, hence
\[
\begin{aligned}
&
\int_{(\R^\times)^N}J_{D(\boldsymbol b,\boldsymbol B)}(\boldsymbol c)
\prod_q\chi_{z_q-1}^{\ell_q}(c_q)\,d\boldsymbol c \to 
\int_{(\R^\times)^N}J(\boldsymbol c)
\prod_q\chi_{z_q-1}^{\ell_q}(c_q)\,d\boldsymbol c.
\end{aligned}
\]
On the right hand side of \eqref{eq:JClimit}, the integral over $D(\boldsymbol b,\boldsymbol B)$ factors
into one-dimensional integrals, and
\eqref{eq:reciprocal-Mellin-evaluation}
gives
\[
\begin{aligned}
&\int_{D(\boldsymbol b,\boldsymbol B)}
\prod_{\alpha\in A_w}
e(x_\alpha^{-1})
\chi_{-L_\alpha(z)-1}^{
\kappa_\alpha(\boldsymbol\ell)}(x_\alpha)\,dx\to
\prod_{\alpha\in A_w}
G_{\kappa_\alpha(\boldsymbol\ell)}(L_\alpha(z)).
\end{aligned}
\]
Combining these limits proves the lemma.
\end{proof}
Finally, we prove the convergence of Mellin inversion for $J(\boldsymbol c)$, thereby justifying the formally derived Mellin--Barnes representation of $\mathcal I^{(R)}_w$. For this, we recall the well-known fact that an integrable, locally Hölder continuous function admits pointwise Fourier inversion as an improper integral, converging independently at both ends. See \cite[Theorem~(6.1) of Chapter~II and Theorem~(1.3) of Chapter~XVI]{zygmund2002trig} for the proof of this fact.

\begin{thm}\label{thm:ordinary}
Let $\mu$ be tempered. For $\sigma$ as in \eqref{eq:lines}, we have
\begin{equation}\label{eq:MB}
 \mathcal I_w(y,\mu,\delta)
=
 \frac{C_w(y,\mu,\delta)}{2^{|Q_w|}}
 \sum_{\boldsymbol \ell\in\{0,1\}^{|Q_w|}} \int_{\operatorname{Re}z=\sigma}
 F_{\boldsymbol \ell}(z,y,\mu,\delta)
 \prod_{q\in Q_w}\frac{dz_q}{2\pi i},
\end{equation}
where $F_{\boldsymbol \ell}(z,y,\mu,\delta)$ is given by \eqref{eq:F-endpoint}, as an iterated improper integral. More precisely, for each $\boldsymbol\ell$, the iteration can be performed in any order, and the improper integral converges independently at both ends at each stage.
\end{thm}

\begin{proof}
Write $N=|Q_w|$. For each $\boldsymbol\ell\in\{0,1\}^N$, let
\[
f_{\boldsymbol\ell}(r)
=\sum_{\boldsymbol\varepsilon\in\{\pm1\}^N}
\Bigl(\prod_q\varepsilon_q^{\ell_q}\Bigr)
f_{\boldsymbol\varepsilon}(r).
\]
Using orthogonality, we can invert the sum and write
\[
f_{\boldsymbol\varepsilon}(r)
=2^{-N}\sum_{\boldsymbol\ell}
\Bigl(\prod_q\varepsilon_q^{\ell_q}\Bigr)
f_{\boldsymbol\ell}(r).
\]
Since $f_{\boldsymbol\varepsilon}(r)
=e^{\sigma\cdot r}J(\boldsymbol c)$ for
$c_q=\varepsilon_qe^{r_q}$, this gives
\begin{equation}\label{eq:Jcfl}
J(\boldsymbol c)=2^{-N}\sum_{\boldsymbol\ell}
\prod_q\chi_{-\sigma_q}^{\ell_q}(c_q)
\,f_{\boldsymbol\ell}(r).
\end{equation}
This gives a uniform expression for $J(\boldsymbol c)$ on all orthants. By Lemma~\ref{lem:ferbound}, $f_{\boldsymbol\ell}$ satisfies
the bounds \eqref{eq:holder}, and is therefore integrable
and locally H\"older continuous on $\R^N$. Writing $z=\sigma+i t $ and substituting
$c_q=\varepsilon_q e^{r_q}$ in each orthant,
Lemma~\ref{lem:Jcmellin} gives
\begin{equation}\label{eq:flFourier}
\begin{aligned}
\prod_q G_{\ell_q}(z_q)
\prod_\alpha G_{\kappa_\alpha(\boldsymbol\ell)}(L_\alpha(z))&=\sum_{\boldsymbol\varepsilon}
\Bigl(\prod_q\varepsilon_q^{\ell_q}\Bigr)
\int_{\R^N}
J((\varepsilon_qe^{r_q})_q)
e^{\sigma\cdot r}e^{i t \cdot r}
\,dr \\ &=\int_{\R^N}f_{\boldsymbol\ell}(r)
e^{i t \cdot r}\,dr.
\end{aligned}
\end{equation}
Thus the product on the left hand side is the Fourier
transform of $f_{\boldsymbol\ell}$.

Choose any order of the $N$ coordinates, and write
$r=(r_1,r')$ and $ t =(t_1,t')$
in that order. For fixed $t'$, let
\[
f^{(1)}_{t'}(r_1)
=\int_{\R^{N-1}}
f_{\boldsymbol\ell}(r_1,r')
e^{it'\cdot r'}\,dr'.
\]
Its Fourier transform in $r_1$
is $\widehat f_{\boldsymbol\ell}(t_1,t')$, since $f_{\boldsymbol\ell}\in L^1(\mathbb R^N)$.
Moreover, it follows immediately from \eqref{eq:holder} that
\[
|f^{(1)}_{t'}(r_1)|\ll e^{-\eta'|r_1|},
\quad
|f^{(1)}_{t'}(r_1+h)-f^{(1)}_{t'}(r_1)|
\ll |h|^\beta e^{-\eta'|r_1|}
\]
for some $\eta'>0$ and $|h|\le1$.
Thus the Fourier inversion
theorem described below the proof of Lemma~\ref{lem:Jcmellin} gives
\[
f^{(1)}_{t'}(r_1)
=\int_{\R}
\widehat f_{\boldsymbol\ell}(t_1,t')
e^{-it_1r_1}\,\frac{dt_1}{2\pi},
\]
with convergence independently at both ends. Observe that this process can be iterated. Write
$r'=(r_2,r'')$ and
$t'=(t_2, t'' )$, and for fixed $r_1$, let
\[
f^{(2)}_{ t'' }(r_2)
=\int_{\R^{N-2}}f_{\boldsymbol\ell}(r_1,r_2,r'')
e^{i t'' \cdot r''}\,dr''.
\]
Then the same argument shows that $f^{(2)}_{ t'' }$
is integrable and locally H\"older continuous in $r_2$,
and its Fourier transform is $f^{(1)}_{t'}(r_1)$.
Repeating this process gives
\begin{equation}\label{eq:flinversion}
f_{\boldsymbol\ell}(r)
=\int_{\R^N}
\widehat f_{\boldsymbol\ell}( t )
e^{-i t \cdot r}
\prod_q\frac{dt_q}{2\pi},
\end{equation}
where the integrations can be performed in any order,
with each improper integral converging independently
at both ends.
\par
Finally, we substitute \eqref{eq:flinversion} into
\eqref{eq:Jcfl}. Since $r_q=\log|c_q|$ and
$z_q=\sigma_q+it_q$, we have
\[
\begin{aligned}
\Bigl(\prod_q\chi_{-\sigma_q}^{\ell_q}(c_q)\Bigr)
e^{-i t \cdot r}=\prod_q\sgn(c_q)^{\ell_q}
|c_q|^{-\sigma_q-it_q}=\prod_q\chi_{-z_q}^{\ell_q}(c_q).
\end{aligned}
\]
Together with \eqref{eq:flFourier}, we conclude that
\[
J(\boldsymbol c)
=\frac1{2^N}\sum_{\boldsymbol\ell}
\int_{\Re z=\sigma}
\Bigl(
\prod_q G_{\ell_q}(z_q)
\chi_{-z_q}^{\ell_q}(c_q)
\Bigr)
\prod_{\alpha\in A_w}
G_{\kappa_\alpha(\boldsymbol\ell)}(L_\alpha(z))
\prod_q\frac{dz_q}{2\pi i}.
\]
Setting $c_q=\gamma_q(y)$ and using  \eqref{IwRymudelta}, \eqref{eq:Iwnewdef}, and \eqref{eq:F-endpoint} finishes the proof.
\end{proof}

\section*{Use of artificial intelligence}
ChatGPT was used in developing the analytic and representation-theoretic techniques needed to establish the convergence of integrals appearing in this paper. In particular, the idea of combining the van der Corput
lemma with a Vandermonde argument, as in
\cite{TechnauYesha2023}, in the proof of
Lemma~\ref{lem:exp-poly-vdc} was initially suggested by AI. The construction of integrable $K$-finite vectors in Section~\ref{sec:DIRC} was developed by the author with
AI assistance. ChatGPT also assisted in justifying Mellin inversion in Section~\ref{sec:MB-improper}
by identifying classical Fourier inversion results based on H\"older continuity and by adapting the
preceding oscillatory integral estimates.
\par
Apart from the contributions described above, the mathematical ideas and computations in this paper
were developed by the author independently of AI. ChatGPT was also used for simplifying proofs, proofreading
and revising the manuscript.

\bibliographystyle{plain}
\bibliography{Kim_Bessel}
\end{document}